%% file: t11.tex
\documentclass[11pt]{amsart}

\usepackage{amssymb}
\usepackage{booktabs}
\usepackage{longtable}
\usepackage{url}
\usepackage{tikz}
\usetikzlibrary{arrows.meta,positioning}
\usepackage[hidelinks]{hyperref}

\allowdisplaybreaks
\newtheorem{theorem}{Theorem}[section]
\newtheorem{lemma}[theorem]{Lemma}
\newtheorem{proposition}[theorem]{Proposition}
\newtheorem{corollary}[theorem]{Corollary}
\newtheorem*{maintheorem}{Main Theorem}
\theoremstyle{definition}
\newtheorem{definition}[theorem]{Definition}
\theoremstyle{remark}
\newtheorem{remark}[theorem]{Remark}

\newcommand{\R}{\mathbb{R}}
\newcommand{\Sph}{S^2}
\newcommand{\OO}{\mathrm{O}(3)}
\newcommand{\Sym}{\mathfrak{S}}
\newcommand{\Pstar}{P^{*}}
\newcommand{\Estar}{E^{*}}
\newcommand{\Ucap}{U}
\newcommand{\Lrig}{L_{\mathrm{rig}}}
\newcommand{\epsb}{\bar{\varepsilon}}
\newcommand{\Tthr}{T}
\newcommand{\FD}{\mathrm{FD}}
\newcommand{\Bone}{B_1}
\newcommand{\Bzp}{B_0'}
\newcommand{\Wtot}{W_{\mathrm{tot}}}
\newcommand{\xpin}{x^{\circ}}
\newcommand{\ip}[2]{\langle #1,#2\rangle}
\newcommand{\interior}{\operatorname{int}}

\begin{document}

\title{The Thomson problem for eleven points}

\author{Katherine Xie}
\address{University of California, Irvine, CA, USA}
\email{kathex5@uci.edu}

\author{Jie Wu}
\address{University of California, Irvine, CA, USA}
\email{jiew5@uci.edu}

\author{Xiaohui Xie}
\address{University of California, Irvine, CA, USA}
\email{xhx@uci.edu}

\date{6 December 2026}

\subjclass[2020]{Primary 52C17; Secondary 31C20, 90C22, 65G30}

\keywords{Thomson problem, Coulomb energy, sphere, four-point bound, semidefinite programming, interval arithmetic, computer-assisted proof}

\begin{abstract}
The Thomson problem asks how equal electric charges should be placed on a sphere to minimize the sum of the reciprocals of their pairwise distances. We prove that for eleven points on the unit sphere the minimum energy is $40.5964505081906053866\ldots$. The minimizing configuration has two perpendicular mirror planes, with symmetry group $C_{2v}$, and is unique up to rotations, reflections and relabelling.

The proof combines a global energy lower bound with geometric localization and a quantitative local estimate. Low energy forces exactly two nearly antipodal pairs. Their four endpoints provide a frame, and an exact decomposition of the energy bounds the possible positions of the other seven points. A finite cover of frame space then places every possible minimizer near the candidate, where local rigidity proves uniqueness. The finite certificates are verified by exact rational arithmetic and rigorous interval arithmetic. The accompanying Lean~4 formalization checks the deduction from the certificate facts.
\end{abstract}

\maketitle

\tableofcontents

\section{Introduction}\label{sec:intro}

\subsection{The Thomson problem}
Place $N$ equal electric charges on the unit sphere $\Sph=\{x\in\R^3:|x|=1\}$. Two charges at points $x_i$ and $x_j$ contribute $1/|x_i-x_j|$ to the energy: nearby charges contribute more than distant ones. The total Coulomb energy of $X=(x_0,\ldots,x_{N-1})$ is
\[
 E(X)=\sum_{0\le i<j<N}\frac1{|x_i-x_j|}.
\]
We set $E(X)=+\infty$ if two points coincide. The \emph{Thomson problem} asks which arrangements have the smallest possible energy. A \emph{global minimizer} has energy no greater than that of any other arrangement, including arrangements of a completely different shape.

Rotating or reflecting a configuration does not change its pairwise distances or its energy. Nor does changing the labels of its points. We write $\OO$ for the group of orthogonal transformations of $\R^3$, which includes rotations and reflections, and $\Sym_N$ for the permutations of the $N$ labels. Uniqueness throughout this paper means uniqueness after allowing these transformations.

The problem originates in Thomson's model of the atom~\cite{Thomson1904}. The related problem for logarithmic energy appears in Smale's seventh problem~\cite{Smale1998}. Numerical searches have produced candidate minimizers for many values of $N$~\cite{ErberHockney1991,WalesUlker2006}; see also~\cite{BHS2019}. A numerical search, however, does not exclude an unexamined configuration with slightly smaller energy. A proof must control the entire continuous space of configurations.

\subsection{Known results}\label{sec:known}
The minimizers for $N=2,3,4$ are, respectively, an antipodal pair, an equilateral triangle on a great circle, and a regular tetrahedron. The regular octahedron solves $N=6$~\cite{Yudin1992,KolushovYudin1997}, and the regular icosahedron solves $N=12$~\cite{Andreev1996,Andreev1997}. These last three polyhedra also minimize a much larger class of repulsive energies, as shown by Cohn and Kumar~\cite{CohnKumar2007}. Their proofs use a linear-programming lower bound that equals the energy of the proposed configuration. The case $N=5$, whose minimizer is the triangular bipyramid, required a computer-assisted proof by Schwartz~\cite{Schwartz2013,Schwartz2020}.

Computer-assisted results now cover $7\le N\le10$. For $N=7$, Tran~\cite{TranN7} and Shen~\cite{ShenN7} prove optimality of the pentagonal bipyramid. Kryvonos, Liehr and Taylor~\cite{KLT2026} treat $N=8$, the square antiprism, for a range of Riesz energies including Coulomb energy. Xie proves optimality and uniqueness for $N=9$, the triaugmented triangular prism~\cite{XieN9}, and $N=10$, the bicapped square antiprism~\cite{XieN10}. Exact certification of minimizers with nonrational coordinates from numerical sum-of-squares computations is discussed in~\cite{XieIrr}. The present paper settles the next case, $N=11$; the more symmetric case $N=12$ was already known.

\subsection{Main result}
Let $\Pstar=(p^*_0,\ldots,p^*_{10})$ be the configuration defined in Section~\ref{sec:candidate}. It is invariant under reflection in each of two perpendicular planes. Together with the identity, these reflections and their product, a half-turn, form the group $C_{2v}$ of order four. The configuration is specified by five parameters, determined as the unique stationary point in an explicit rational box. Its energy is
\[
 \Estar=E(\Pstar)=40.5964505081906053866355313583\ldots .
\]

For $X\in(\Sph)^{11}$ define its distance from the shape $\Pstar$ by
\begin{equation}\label{eq:orbitdist}
 d(X,\Pstar)^2
 =\min_{Q\in\OO,\ \sigma\in\Sym_{11}}\sum_{i=0}^{10}
       \|Qx_i-p^*_{\sigma(i)}\|^2 .
\end{equation}
Thus $d=0$ means that $X$ has exactly the same shape as $\Pstar$, allowing reflection and relabelling. The minimum is attained because $\OO$ is compact and $\Sym_{11}$ is finite.

\begin{maintheorem}
\begin{enumerate}
\item For every $X\in(\Sph)^{11}$ with pairwise distinct points, $E(X)\ge\Estar$.
\item Equality holds if and only if $x_i=Qp^*_{\sigma(i)}$ for some $Q\in\OO$ and $\sigma\in\Sym_{11}$.
\item With $E(X)=+\infty$ at collisions, the same conclusions hold on all of $(\Sph)^{11}$.
\end{enumerate}
\end{maintheorem}

In particular, $\Pstar$ is the unique global minimizer up to rotations, reflections and relabelling.

\subsection{Why eleven points are different}\label{sec:why11}
The icosahedron at $N=12$ is determined by its symmetry. At $N=11$, the two mirror symmetries leave five parameters to determine. We specify them by stationarity equations and rigorous rational enclosures, rather than by a closed formula. Rational certificates can establish statements about this exactly defined configuration even though its coordinates are represented by intervals.

There is no antipodal pair in $\Pstar$. The smallest pairwise inner product is approximately $-0.99902$, slightly greater than $-1$. Moreover,
\[
 \sum_{i=0}^{10}p_i^*
 =\bigl(0,0,1+2\cos a^*+4\cos b^*+2\cos d^*+2\cos e^*\bigr)
 \approx(0,0,-0.0132196).
\]
Thus the centre of charge does not coincide with the centre of the sphere. Symmetry alone cannot impose the balancing conditions available for many smaller configurations.

The lower bounds used here also leave a small but significant gap. A linear-programming bound uses pairwise distances; semidefinite programming incorporates additional constraints from triples or quadruples. The three-point bounds computed for this problem leave a numerical gap of about $4\cdot10^{-2}$. The certified four-point bound of degree nine is much closer:
\[
 E(X)\ge\Lrig,\qquad \Estar-\Lrig\approx4.32\cdot10^{-7}.
\]
This bound by itself does not exclude a competing configuration whose energy lies between $\Lrig$ and $\Estar$. The proof must show that every configuration in this narrow energy range is close to $\Pstar$, where a local estimate can distinguish it from $\Pstar$. Nearby deformations have arbitrarily small positive energy differences, so a fixed numerical tolerance cannot establish uniqueness.

\subsection{Proof overview}\label{sec:architecture}
We use the rational energy cap
\[
 \Ucap=\frac{4059645051}{10^8}=40.59645051>\Estar.
\]
Only configurations with $E(X)\le\Ucap$ need further analysis. Call a pair \emph{marked} if its inner product is at most $-99/100$: the points of a marked pair are nearly antipodal. The candidate has exactly two such pairs, $\{1,7\}$ and $\{2,8\}$. Write $k(X)$ for their number.

\begin{figure}[ht]
\centering
\input{figs/proof-flow.tex}
\caption{Structure of the proof. Every configuration falls into one of three cases. Collisions and configurations with $E(X)>\Ucap$ have energy strictly greater than $\Estar$. Configurations with distinct points and $E(X)\le\Ucap$ pass through Propositions~\ref{prop:A}, \ref{prop:B} and~\ref{prop:C}; the final estimate $E(X)-\Estar\ge d(X,\Pstar)^2/500$ gives both the lower bound and the equality case $d=0$.}\label{fig:proof-flow}
\end{figure}
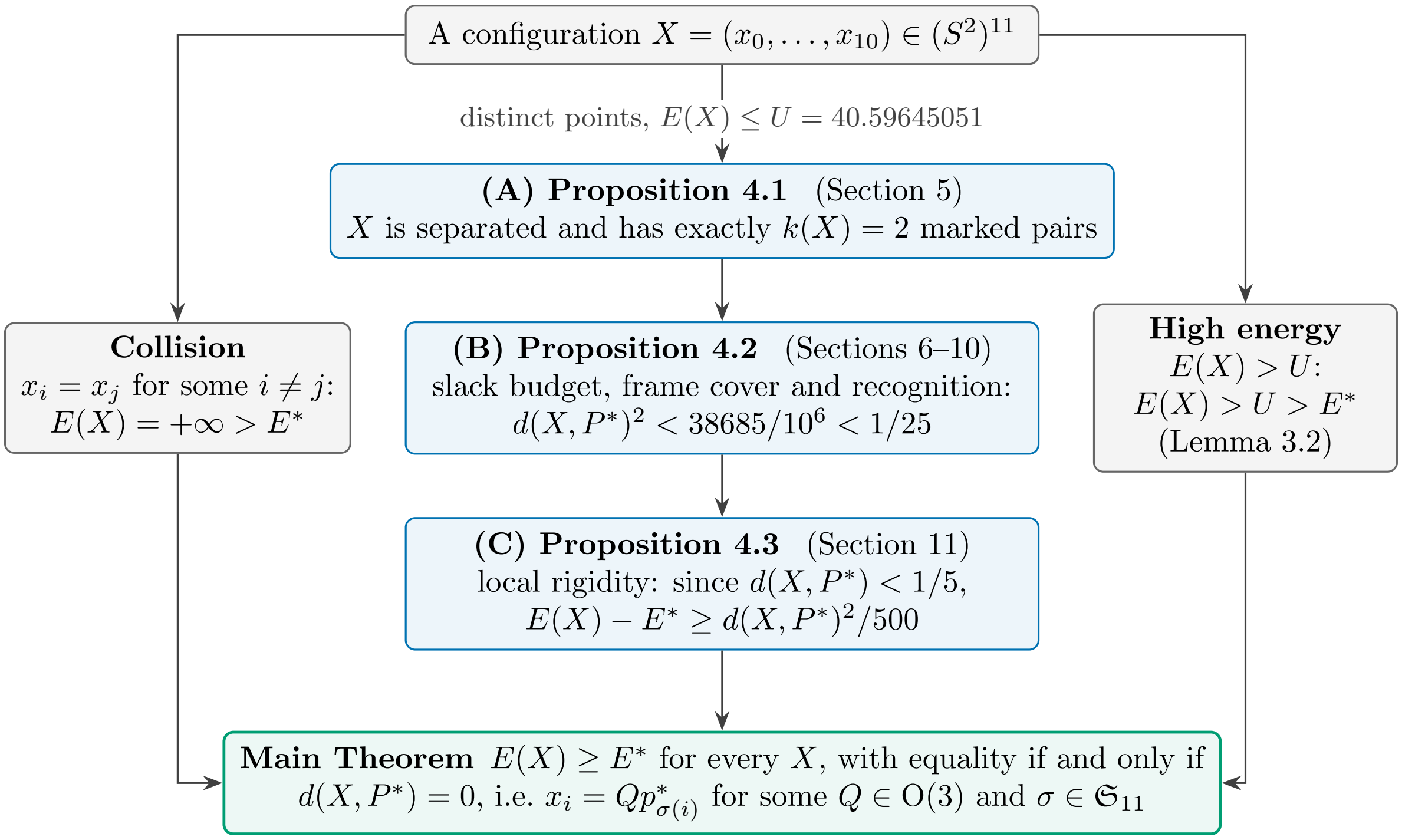

The proof has three parts, summarized in Figure~\ref{fig:proof-flow}.
\begin{enumerate}
\item[(A)] \emph{Low energy forces two marked pairs.}
An energy bound first prevents any two points from being too close. This makes the marked pairs disjoint. Three semidefinite certificates then exclude every possible value of $k$ except $2$.
\item[(B)] \emph{The two pairs determine a frame that locates the configuration.}
The four endpoints form a frame, described by five coordinates after orthogonal transformations and relabellings of the endpoints are removed. The global certificate gives an exact decomposition
\[
 E-\Lrig=\sum_{|Q|=4}W(Q)+\text{nonnegative terms},
\]
where each quadruple contribution $W(Q)$ is nonnegative. Low energy therefore leaves only a small total budget for these contributions. For each frame outside a small neighbourhood of the candidate frame, a capacity argument shows that seven further separated points cannot fit without exceeding that budget. An exhaustive finite cover verifies this assertion for every frame. In the remaining neighbourhood, the budget forces the seven points into seven small regions and gives
\[
 d(X,\Pstar)^2<\frac{38685}{10^6}<\frac1{25}.
\]
\item[(C)] \emph{Local rigidity closes the gap.}
For every configuration with $d(X,\Pstar)\le1/5$,
\[
 E(X)-\Estar\ge\frac{d(X,\Pstar)^2}{500}.
\]
Thus every sufficiently close configuration has strictly greater energy unless it is congruent to $\Pstar$.
\end{enumerate}

The capacity argument in (B) has a simple geometric basis: a sufficiently narrow cone contains at most one point of a separated configuration. If seven points must occupy fewer than seven such cones, one point must escape. The certificates give a lower bound on the score contribution of an escaping point, or on the sum of the contributions when seven different cones are occupied.

The finite inequalities are checked using exact rational arithmetic and rigorous interval arithmetic, which encloses the true value of each quantity with proved error bounds. The numerical optimization finds certificates; the arithmetic checks establish their validity on whole regions. A Lean~4 formalization verifies the deduction of the Main Theorem from these externally checked certificate facts. The code, certificates and formalization are archived at \url{https://doi.org/10.5281/zenodo.24915372}, Version~1.1.0.

\subsection*{Organization}
Section~\ref{sec:notation} fixes notation and constants; Section~\ref{sec:candidate} defines $\Pstar$. Section~\ref{sec:proof} states (A)--(C) precisely and derives the Main Theorem. Section~\ref{sec:ksplit} proves (A). Sections~\ref{sec:global}--\ref{sec:cover} prove (B), passing from the global bound to the frame, the capacity argument, recognition and the frame cover. Section~\ref{sec:local} proves (C). The appendices give the exact constants, the candidate's isolating box, the semidefinite block formulas, certificate statistics and the verification methods.

\section{Notation and constants}\label{sec:notation}

This section fixes the notation used throughout: the pair and quadruple functionals, separation and marked pairs, and the exact energy constants $\Ucap$, $\Lrig$, $\epsb$ and $\Tthr$ that define the energy cap and the slack budget.

\subsection{Pair functionals}
Throughout, $X=(x_0,\dots,x_{10})\in(\Sph)^{11}$ and $t_{ij}=\ip{x_i}{x_j}\in[-1,1]$. For real matrices, $\ip{G}{M}=\operatorname{tr}(G^{\mathsf T}M)$ denotes the entrywise inner product. Put $f(t)=(2-2t)^{-1/2}$ for $-1\le t<1$, with $f(1)=+\infty$; then $|x_i-x_j|^2=2-2t_{ij}$. For a function $h$ on $[-1,1]$ write
\[
  L_2(h)=\frac{1}{55}\sum_{i<j}h(t_{ij}),\qquad\text{so that}\qquad E=55\,L_2(f).
\]
For a $4$-subset $Q=\{i,j,k,l\}$ (listed in a fixed order) let
\[
  z(Q)=(t_{01},t_{02},t_{03},t_{12},t_{13},t_{23})\in[-1,1]^6
\]
be its six Gram entries, indexed by the positions of the four indices.

\begin{definition}
$X$ is \emph{separated} if $t_{ij}\le 73/100$ for all $i\neq j$. A pair $\{i,j\}$ is \emph{marked} if $t_{ij}\le-99/100$ (ties are marked), and $k=k(X)$ is the number of marked pairs.
\end{definition}

\subsection{Energy constants}\label{sec:constants}
The energy cap and the slack thresholds are the exact rationals
\[
 \Ucap=\frac{4059645051}{10^8},\qquad
 \epsb=\frac{4337752}{10^{13}},\qquad
 \Tthr=\frac{21}{20}\epsb=\frac{11386599}{25\cdot10^{12}}.
\]
The exact rational lower bound $\Lrig\approx40.5964500762248812$ is given in Appendix~\ref{app:energyconstants}. The certified inequalities
\[
 \Estar<\Ucap,\qquad \Ucap-\Lrig<\epsb<\Tthr
\]
give an energy cap above the candidate and a strictly larger threshold for excluding regions. Numerically,
\[
 \Ucap-\Estar\approx1.81\cdot10^{-9},
 \qquad \epsb-(\Ucap-\Lrig)\approx8.1160\cdot10^{-14}.
\]

\section{The candidate configuration}\label{sec:candidate}

This section defines the candidate $\Pstar$ as the certified stationary point of a five-parameter $C_{2v}$-invariant family (Definition~\ref{def:candidate} and Lemma~\ref{lem:pstar}) and records the enclosure of $\Estar$ used throughout. Figure~\ref{fig:candidate} shows a projection of the configuration.

\subsection{The symmetric family}
Let $\theta=(a,b,c,d,e)\in\R^5$. The family $P(\theta)=(p_0,\dots,p_{10})$ is
\begin{align*}
 p_0&=(0,0,1), \\
 p_{1},p_{2}&=(0,\pm\sin a,\cos a),\\
 p_{3},p_4,p_5,p_6&=(s_1\sin b\cos c,\ s_2\sin b\sin c,\ \cos b),\quad (s_1,s_2)=(-,-),(+,+),(+,-),(-,+),\\
 p_7,p_8&=(0,\mp\sin d,\cos d),\\
 p_9,p_{10}&=(\mp\sin e,0,\cos e).
\end{align*}
It is invariant under the group $C_{2v}$ generated by the reflections in the planes $x=0$ and $y=0$; the point orbits are $\{0\}$, $\{1,2\}$, $\{7,8\}$, $\{9,10\}$, $\{3,4,5,6\}$. Write $E_{\mathrm{red}}(\theta)=E(P(\theta))$.

\begin{definition}[The candidate]\label{def:candidate}
Let $\Theta^*=\prod_{\theta\in\{a,b,c,d,e\}}[\theta^-,\theta^+]\subset\R^5$ be the rational box listed in Appendix~\ref{app:box}; its endpoints are dyadic rationals and each of its five intervals has width less than $5.2\cdot10^{-62}$. By Lemma~\ref{lem:pstar}, $\nabla E_{\mathrm{red}}$ has exactly one zero $\theta^*$ in $\Theta^*$. We define $\Pstar:=P(\theta^*)$ and $\Estar:=E(\Pstar)$.
\end{definition}

\begin{lemma}[Certified stationary configuration]\label{lem:pstar}
$\nabla E_{\mathrm{red}}$ has a unique zero $\theta^*$ in a Krawczyk box $\mathbf X_0$ of half-width about $10^{-6}$ per coordinate, and $\theta^*\in\Theta^*\subset\mathbf X_0$. The Krawczyk condition also holds on $\Theta^*$ itself, so $\Theta^*$ is an isolating box. The configuration $\Pstar=P(\theta^*)$ is a critical point of $E$ on $(\Sph)^{11}$. Its energy $\Estar$ lies in a rational interval of width $\approx2.65\cdot10^{-122}$, and $\Estar<\Ucap$. The full group of orthogonal symmetries of $\Pstar$ is $C_{2v}$.
\end{lemma}

To $30$ digits (from the certified enclosure),
\begin{gather*}
 a^*\approx1.02943032733847639805755334034,\quad b^*\approx1.40163094785880506566575736134,\\
 c^*\approx0.518989011508142739469910292699,\quad d^*\approx2.15637467152900214567725855358,\\
 e^*\approx2.50808309209480437787573165962 .
\end{gather*}
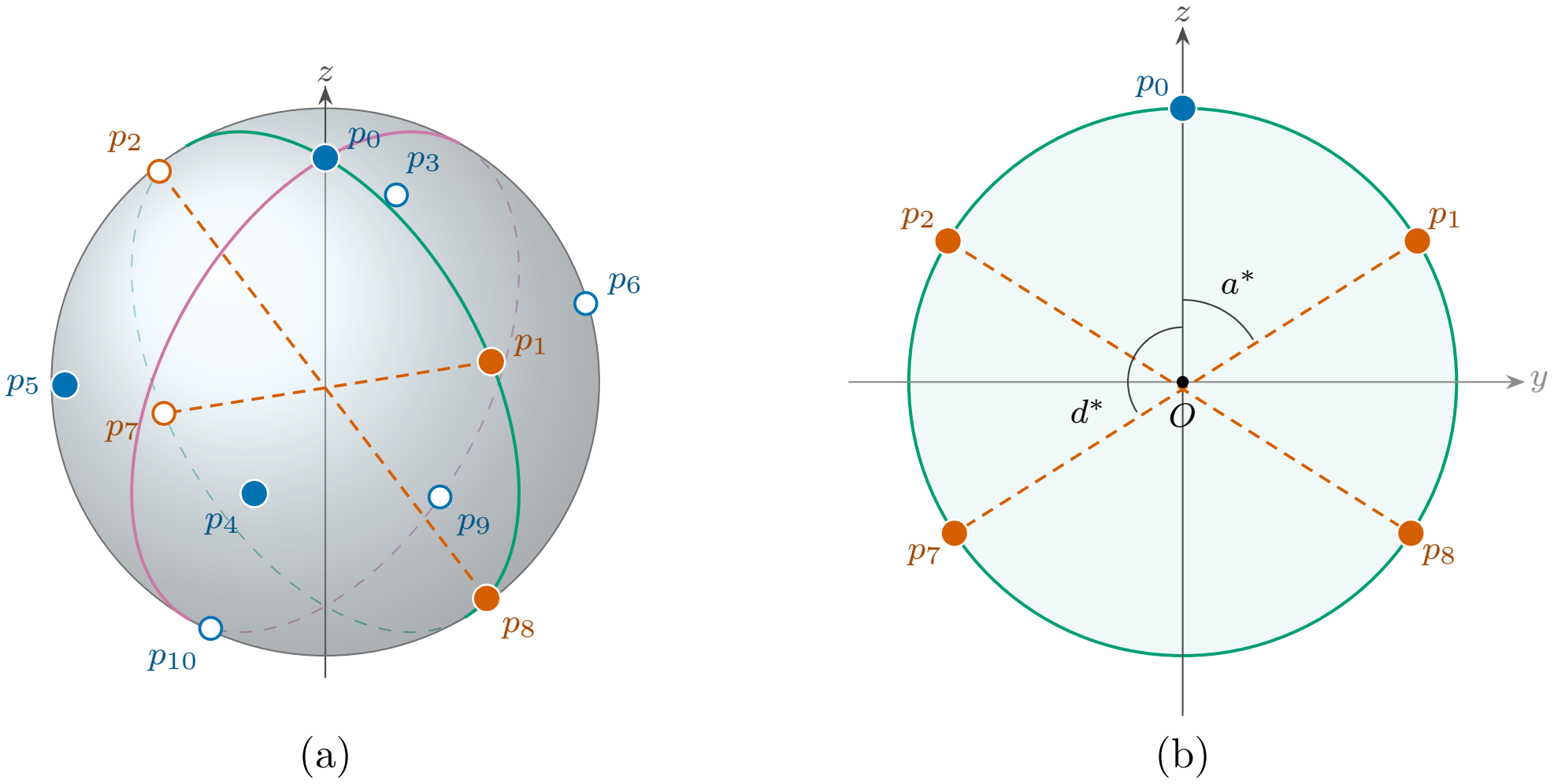
\begin{figure}[ht]
\centering
\input{figs/configuration.tex}
\caption{The candidate $\Pstar$. (a) Orthographic view of the unit sphere from the direction with azimuth $45^\circ$ and elevation $35^\circ$; the $z$-axis is the axis of the half-turn in $C_{2v}$. The two mirror planes $x=0$ (green) and $y=0$ (purple) meet the sphere in great circles, drawn solid on the visible hemisphere and dashed behind it. Filled markers are on the visible hemisphere, open markers behind it. The endpoints of the two marked, nearly antipodal pairs $\{1,7\}$ and $\{2,8\}$ are shown in vermilion, joined by dashed chords. (b) The mirror plane $x=0$ in coordinates $(y,z)$. It contains $p_0,p_1,p_2,p_7,p_8$; $p_1$ and $p_2$ have polar angle $a^*$, and $p_7$ and $p_8$ have polar angle $d^*$. Since $a^*+d^*\approx\pi+0.044$, the chords $p_1p_7$ and $p_2p_8$ pass at distance about $0.022$ from the centre $O$. Coordinates are computed from the family $P(\theta)$ at the midpoint of $\Theta^*$ and rounded to five decimals for this illustration.}\label{fig:candidate}
\end{figure}

The largest inner product in $\Pstar$ is $\approx0.52191$, the smallest is $\approx-0.99902$, and the minimum pair distance is $\approx0.97784$ (diagnostics, not used in the proof).

\begin{proof}
(1) \emph{Krawczyk.} The gradient and Hessian of $E_{\mathrm{red}}$ are evaluated by second-order forward-mode automatic differentiation in Arb ball arithmetic~\cite{Johansson2017}. The Krawczyk operator~\cite{Krawczyk1969,Moore2009}
\[
K(\mathbf X)=\hat x-Y\,F(\hat x)+(I-Y\,F'(\mathbf X))(\mathbf X-\hat x),\qquad F=\nabla E_{\mathrm{red}},
\]
satisfies $K(\mathbf X)\subset\interior\mathbf X$, with $\hat x$ the midpoint and $Y$ an approximate inverse of $F'(\hat x)$. The inclusion, checked by strict endpoint comparisons, gives existence and uniqueness of the zero in $\mathbf X$. This inclusion is verified both for $\mathbf X=\mathbf X_0$ and for $\mathbf X=\Theta^*$.

(2) \emph{Symmetric criticality.} Combine each reflection with the permutation it induces on the labels. This action fixes $P(\theta)$ and preserves $E$, so the Riemannian gradient lies in the fixed tangent subspace $V$. In the order $\{0\}$, $\{1,2\}$, $\{3,4,5,6\}$, $\{7,8\}$, $\{9,10\}$, the fixed tangent dimensions are $0,1,2,1,1$: the north pole has no fixed tangent direction, each two-point orbit contributes one, and the four-point orbit contributes two. The five parameter derivatives span these directions when $\sin b\ne0$, as holds throughout $\Theta^*$. Thus $dP_\theta(\R^5)=V$, and $\nabla E_{\mathrm{red}}(\theta^*)=0$ implies $\nabla E(\Pstar)=0$. This is a direct instance of symmetric criticality~\cite{Palais1979}.

(3) \emph{Energy.} $\Estar$ is enclosed by the mean-value form on the final box, and $\Estar<\Ucap$ is checked exactly against the rational upper endpoint.

Interval substitution also gives
\[
 -\frac{1321964}{10^8}
 <1+2\cos a^*+4\cos b^*+2\cos d^*+2\cos e^*
 <-\frac{1321963}{10^8}.
\]
Any orthogonal symmetry of $\Pstar$ fixes this nonzero sum and hence fixes the $z$-axis pointwise. The five height levels are distinct. The horizontal projections of the two-point layers onto the $x$- and $y$-axes force each of these axes to be preserved. The only possibilities are the four maps $\operatorname{diag}(\pm1,\pm1,1)$, all of which preserve $\Pstar$. Thus its full orthogonal symmetry group is $C_{2v}$.
\end{proof}

\section{The main theorem and its reduction to three propositions}\label{sec:proof}

The Main Theorem follows from three propositions. Recall that $X$ is \emph{separated} if $t_{ij}\le73/100$ for all $i\ne j$, and that $k(X)=\#\{i<j:t_{ij}\le-99/100\}$.

\begin{proposition}[A: low energy forces $k=2$]\label{prop:A}
For every $X\in(\Sph)^{11}$ with pairwise distinct points,
\[
 E(X)\le\Ucap=\frac{4059645051}{10^8}\quad\Longrightarrow\quad t_{ij}<\frac{73}{100}\ (i\ne j)\quad\text{and}\quad k(X)=2 .
\]
\end{proposition}

\begin{proposition}[B: low-energy configurations with $k=2$ enter the local neighbourhood]\label{prop:B}
For every $X\in(\Sph)^{11}$ with pairwise distinct points,
\[
 E(X)\le\Ucap\ \text{ and }\ k(X)=2\quad\Longrightarrow\quad d(X,\Pstar)^2<\frac{38685}{10^6}<\frac1{25}.
\]
\end{proposition}

\begin{proposition}[C: local rigidity]\label{prop:C}
For every $X\in(\Sph)^{11}$, $d(X,\Pstar)\le1/5$ implies $E(X)-\Estar\ge d(X,\Pstar)^2/500$.
\end{proposition}

Proposition~\ref{prop:C} is Corollary~\ref{cor:local} of the local theorem (Theorem~\ref{thm:local}), proved in Section~\ref{sec:local}. Proposition~\ref{prop:A} is proved in Section~\ref{sec:ksplit}, and Proposition~\ref{prop:B} in Sections~\ref{sec:global}--\ref{sec:cover}.

\begin{proof}[Proof of the Main Theorem, given Propositions~\ref{prop:A}--\ref{prop:C}]
Let $X\in(\Sph)^{11}$.

\emph{Collisions.} If $x_i=x_j$ for some $i\ne j$, then $E(X)=+\infty>\Estar$, and $X$ is not in the orbit of $\Pstar$, whose points are distinct. Assume from now on that the points are distinct.

\emph{High energy.} If $E(X)>\Ucap$, then $E(X)>\Ucap>\Estar$ by Lemma~\ref{lem:pstar}, and $X$ is not in the orbit.

\emph{Low energy.} If $E(X)\le\Ucap$, then $k(X)=2$ by Proposition~\ref{prop:A}, so $d(X,\Pstar)^2<38685/10^6$ by Proposition~\ref{prop:B}; in particular $d(X,\Pstar)<1/5$. By Proposition~\ref{prop:C}, $E(X)-\Estar\ge d(X,\Pstar)^2/500\ge0$.

Hence $E(X)\ge\Estar$ for every $X$. If $E(X)=\Estar$, then $E(X)\le\Ucap$, so $d^2/500\le E(X)-\Estar=0$ and $d=0$. Since the minimum in~\eqref{eq:orbitdist} is attained ($\OO$ is compact and $\Sym_{11}$ finite), there are $Q\in\OO$ and $\sigma\in\Sym_{11}$ with $\sum_i\|Qx_i-p^*_{\sigma(i)}\|^2=0$, i.e.\ $x_i=Q^{-1}p^*_{\sigma(i)}$; improper $Q$ are allowed. Conversely, every point of the orbit has energy $\Estar$ by invariance. Statement~(3) of the Main Theorem is the collision case.
\end{proof}

The dependencies in Proposition~\ref{prop:B} are acyclic. Transported regions reduce to the reference box $\Bzp$ of Section~\ref{sec:boxes}; annular exclusion and recognition treat $\Bzp$; recognition uses chart assignment and the distance bound. The local theorem enters only through Proposition~\ref{prop:C}.

\section{\texorpdfstring{Proposition (A): low energy forces $k=2$}{Proposition (A): low energy forces k=2}}\label{sec:ksplit}

This section proves Proposition~\ref{prop:A}. Section~\ref{sec:wd} explains how a weak-duality certificate with count bins gives an energy lower bound that depends only on how many pair inner products fall into each bin. With such bounds, Lemma~\ref{lem:sep} shows that low energy forces separation, Lemma~\ref{lem:ksplit} shows that the marked pairs form a matching, and Lemma~\ref{lem:threecert} excludes every number $k\ne2$ of marked pairs.

\subsection{Weak-duality certificates with count bins}\label{sec:wd}
All semidefinite certificates in this paper have the same structure. A certificate $C$ consists of finitely many original blocks $M_b(y)$, each positive semidefinite at $y=y(X)$ for every real separated configuration (the block families and their positivity proofs are recalled in Appendix~\ref{app:sdp}; the arguments do not depend on any pair count), compressions $U_j$ and positive definite Gram matrices $G_j$ for its pieces, multipliers for the vanishing rows $L_4(\det G_4\cdot z^g)=0$, a univariate polynomial $p_C$ and a residual vector $s_C$, such that
\[
 L_2(p_C)+s_C\cdot y=\sum_b\ip{\hat G_b}{M_b(y)}+\eta_C\cdot\mathcal E y
\]
identically in the coordinates $y$ (Section~\ref{sec:global}). Here $\mathcal E y(X)=0$ records the determinant equalities, so the right-hand side is nonnegative at $y=y(X)$. Since $|y_v|\le1$, this gives $\sum_{i<j}p_C(t_{ij})=55L_2(p_C)\ge-55\|s_C\|_1$. If $[-1,73/100]$ is split into bins $I_1,\dots,I_m$ (each cut point assigned to one of its two adjacent bins; since every level is certified on the closed hull, either assignment is valid, and the assignment used is stated for each certificate) and $\lambda_b\le\min_{\bar I_b}(f-p_C)$ is certified on the closed hull of each bin, then for every separated $X$
\begin{equation}\label{eq:countbound}
 E(X)=\sum_{i<j}(f-p_C)(t_{ij})+\sum_{i<j}p_C(t_{ij})\ \ge\ \sum_bn_b(X)\,\lambda_b-55\|s_C\|_1,
\end{equation}
where $n_b(X)$ is the number of pairs with $t_{ij}\in I_b$. This holds at \emph{every} realized count, ties included. The global bound (Theorem~\ref{thm:lrig}) is the case of a single bin.

\subsection{Separation}
\begin{lemma}[Separation]\label{lem:sep}
For every $X\in(\Sph)^{11}$ with distinct points, $E(X)\le\Ucap$ implies $t_{ij}<73/100$ for all $i\ne j$.
\end{lemma}

\begin{proof}
A two-point (Delsarte--Goethals--Seidel~\cite{DGS1977}) linear-programming bound with count bins. Take $g=\sum_ka_kP_k$ (Legendre polynomials) with $a_k\ge0$ for $k\ge1$, and bin minima $m_k\le\inf_{\text{bin}}(f-g)$. Then $E\ge B(g)+\sum_kn_km_k$ with $B(g)=(121a_0-11g(1))/2$ and $n_k$ the bin counts. Use the bins $[-1,73/100)$ and $[73/100,1)$, assigning the cut to the second bin. A pair with $t\ge73/100$ then forces a positive count in that bin, and the resulting bound exceeds $\Ucap$ with a certified margin approximately $4.16\cdot10^{-3}$. The scalar inequalities $f\ge g+m_k$ are certified by exact polynomial root isolation applied to $R=1-(2-2t)(g+m_k)^2$ where $g+m_k>0$; where $g+m_k\le0$ they are automatic. At $t=1$ the collision convention applies.
\end{proof}

\subsection{The matching lemma}
\begin{lemma}[Marked-pair matching]\label{lem:ksplit}
If $X$ is separated, the marked pairs form a matching; hence $k\in\{0,1,\dots,5\}$. If $k=2$, the four endpoints admit exactly $8=2!\cdot2^2$ pair-compatible labellings $(a,a',b,b')$.
\end{lemma}

\begin{proof}
If $t_{ij}\le-99/100$ and $t_{il}\le-99/100$ with $j\ne l$, then $x_j,x_l$ lie within angle $\theta=\arccos(99/100)$ of $-x_i$, so $t_{jl}\ge\cos2\theta=2(99/100)^2-1=4801/5000>73/100$, contradicting separation. A matching on $11$ vertices has at most $5$ edges. The labellings: choose which pair is $(a,a')$ ($2$ ways) and orient each pair ($2^2$ ways).
\end{proof}

\subsection{The three-certificate exclusion lemma}
Let $c_1=-99/100$ and $c_2=-971/1000$, and put
\[
 k(X)=\#\{i<j:t_{ij}\le c_1\},\qquad j(X)=\#\{i<j:t_{ij}\le c_2\}.
\]
Since $c_1<c_2$, the counts satisfy $0\le k(X)\le j(X)\le55$, and the disjoint bins $[-1,c_1]$, $(c_1,c_2]$, $(c_2,73/100]$ contain $k$, $j-k$ and $55-j$ pairs.

Three degree-$9$ face-program certificates are used: $C_1$ and $C_2$, with three bins and levels $\lambda_0^C,\lambda_1^C,\lambda_2^C$ ($C\in\{C_1,C_2\}$), and $C_3$, with two bins $[-1,c_1]$, $(c_1,73/100]$ and levels $\lambda_-^{C_3},\lambda_+^{C_3}$. Their coefficients and certified scalar bounds are exact rationals in the archive.

\begin{lemma}[Three-certificate exclusion]\label{lem:threecert}
For every pairwise distinct $X\in(\Sph)^{11}$ with $t_{ij}\le73/100$ for all $i<j$,
\begin{align*}
 E(X)&\ge k(X)\lambda_0^C+(j(X)-k(X))\lambda_1^C+(55-j(X))\lambda_2^C-55\|s_C\|_1,\qquad C\in\{C_1,C_2\},\\
 E(X)&\ge k(X)\lambda_-^{C_3}+(55-k(X))\lambda_+^{C_3}-55\|s_{C_3}\|_1 .
\end{align*}
These inequalities imply
\[
 k(X)\in\{0,1,3,4,5\}\quad\Longrightarrow\quad E(X)>\Ucap .
\]
\end{lemma}

\begin{proof}
The three inequalities are~\eqref{eq:countbound} for the three certificates. Write $L_C(k,j)$ for their right-hand sides. They are affine in $(k,j)$; the exact slopes (denominator $2^{64}$) are
\[
\begin{array}{lll}
 \partial_kL_{C_1}=-11080698387298579/2^{64}, & \partial_jL_{C_1}=-8928647665346627/2^{64},\\
 \partial_kL_{C_2}=-4238749128424365/2^{64}, & \partial_jL_{C_2}=8544050024354787/2^{64},\\
 \partial_kL_{C_3}=51098091074773195/2^{64}. &
\end{array}
\]
The integer pairs $(k,j)$ with $0\le k\le j\le55$ and $k\ne2$ (and $k\le5$, Lemma~\ref{lem:ksplit}) are covered as in Table~\ref{tab:threecert}; on each region the minimum of the affine bound is attained at the listed vertex, and the exact margin over $\Ucap$ there is positive.
\end{proof}

\begin{table}[ht]
\centering\small
\caption{The three-certificate case analysis. The displayed margins are rounded; their exact values are in Appendix~\ref{app:countmargins}.}\label{tab:threecert}
\begin{tabular}{@{}llll@{}}
\toprule
counts & certificate & minimum at & margin $L_C-\Ucap$\\
\midrule
$k\in\{0,1\}$, $k\le j\le2$ & $C_1$ & $(k,j)=(1,2)$ & $\approx1.50456136\cdot10^{-4}$\\
$k\in\{0,1\}$, $3\le j\le55$ & $C_2$ & $(k,j)=(1,3)$ & $\approx7.48601612\cdot10^{-5}$\\
$k\in\{3,4,5\}$, $k\le j\le55$ & $C_3$ & $k=3$ & $\approx4.87780920\cdot10^{-4}$\\
\bottomrule
\end{tabular}
\end{table}

\begin{proof}[Proof of Proposition~\ref{prop:A}]
Let $X$ have distinct points and $E(X)\le\Ucap$. By Lemma~\ref{lem:sep}, $X$ is separated. By Lemma~\ref{lem:ksplit}, $k(X)\in\{0,\dots,5\}$. By Lemma~\ref{lem:threecert}, every value other than $2$ forces $E(X)>\Ucap$. Hence $k(X)=2$. Ties at the cut points are included, since $k$ and $j$ count the closed conditions $t_{ij}\le c_1$ and $t_{ij}\le c_2$.
\end{proof}

\begin{remark}
Analytically, the positive slope of $L_{C_3}$ alone excludes every $k\ge3$; the matching bound $k\le5$ is used only to make the case analysis a finite enumeration, which is how it is verified.
\end{remark}

\section{Proposition (B), I: the global bound and the slack budget}\label{sec:global}

A lower bound slightly below $\Estar$ becomes useful when its deficit is decomposed into nonnegative local contributions. The degree-$9$ four-point certificate gives both the unrestricted bound $E\ge\Lrig$ (Theorem~\ref{thm:lrig}) and such a decomposition of $E-\Lrig$. The main output is Lemma~\ref{lem:nslack}: if $E\le\Ucap$, then for every $4$-point frame $A$ the sum $S_A$ of the quadruple scores $W$ over the quadruples that meet $A$ in at least two points is at most the slack budget $\epsb$. Sections~\ref{sec:frame}--\ref{sec:cover} use only this consequence and the positivity of $W$.

\subsection{The four-point certificate}
The global bound comes from a degree-$9$ complete exact-face four-point program, a moment relaxation in the sense of Lasserre~\cite{Lasserre2001} adapted to point configurations as in~\cite{BachocVallentin2008,deLaat2020,dLMOV2022}.

\emph{Coordinates.} Let $y=y(X)$ be the vector of normalized averages of monomials in the Gram entries over ordered tuples of distinct indices; thus $|y_v|\le1$ for every coordinate. The pair coordinates are $y_{(j,0,0)}=L_2(t^j)$ and $y_{(0,0,0)}=1$.

\emph{Blocks and pieces.} The program has $12$ \emph{original blocks}, indexed by $b\in\{1,\dots,12\}$, with moment or localizing matrices $M_b(y)$; each $M_b(y(X))$ is positive semidefinite for every real separated configuration $X$ (Appendix~\ref{app:sdp}). The certificate compresses them into $23$ \emph{pieces}, indexed by $j\in\{1,\dots,23\}$; piece $j$ belongs to the block $b(j)$ and carries a Gram matrix $G_j$, checked positive definite by exact Bareiss elimination (all leading principal minors positive), and a rational compression $U_j$; positive normalization factors are included in $G_j$. Any real $U_j$ preserves positive semidefiniteness, so neither orthogonality nor full rank is needed. For each block put
\[
 \hat G_b:=\sum_{j:\,b(j)=b}U_jG_jU_j^{\mathsf T},\qquad B_b:=\ip{\hat G_b}{M_b(y)}\ge0 .
\]
The block families are: four-point moment blocks; localizers by the three-vector Gram determinant $\Delta$; box localizers $(t+1)(73/100-t)$; three-point blocks with coincidence weights $9,1,1,1,1/10$; a symmetric three-point sum-of-squares block; two-rooted kernels with pattern weights $1,9,72$; localized kernels; and $1{,}985$ determinant equalities $\det G_4=0$, which vanish for any four vectors in $\R^3$. Formulas and positivity proofs are in Appendix~\ref{app:sdp}.

\emph{Weak duality.} With $g:=\sum_bA_b^*(\hat G_b)+\mathcal E^{\mathsf T}\eta$, where $A_b^*$ is the adjoint of $y\mapsto M_b(y)$ and $\eta$ are the (signed) multipliers of the equality rows $\mathcal E y=0$, the certificate provides an exact identity in the coordinates
\begin{equation}\label{eq:weakdual}
  g\cdot y=L_2(p)+s\cdot y=\sum_b B_b+\eta\cdot\mathcal E y .
\end{equation}
For $y=y(X)$ the equality term vanishes, so the expression equals $\sum_b B_b$. Here $p(t)=\sum_{j\le18}g_{(j,0,0)}t^j$ collects the pair coordinates (a univariate polynomial of degree $18$) and $s$ collects the remaining $6{,}431$ coordinates, with $\|s\|_1\approx1.4\cdot10^{-17}$. Let $\lambda$ be a certified lower bound for $f-p$ on $[-1,73/100]$; Arb branch-and-bound gives $\min(f-p)\ge 0.7381172741131796$.

\begin{theorem}[Global lower bound]\label{thm:lrig}
For every $X\in(\Sph)^{11}$, $E(X)\ge\Lrig$ (with $E=+\infty$ at collisions).
\end{theorem}

\begin{proof}
If $X$ is separated, then $L_2(f-p)\ge\lambda$ and $s\cdot y\le\|s\|_1$, so by~\eqref{eq:weakdual}
\[
 E=55L_2(f)=55\bigl(L_2(f-p)+L_2(p)\bigr)\ge55\bigl(\lambda-\|s\|_1\bigr)=\Lrig .
\]
If $X$ has a collision, $E=+\infty$. If $X$ has distinct points and is not separated, then $E>\Ucap\ge\Lrig$ by Lemma~\ref{lem:sep} (in its contrapositive form).
\end{proof}

\subsection{The exact decomposition}
Let $\mathrm{ORD}\subset\{1,\dots,12\}$ be the set of the three \emph{ordinary} original blocks: the four-point moment block and the $\Delta$- and box-localized blocks. They own $10$ of the $23$ pieces; the other $9$ blocks own $13$. Combining~\eqref{eq:weakdual} with $\Lrig=55(\lambda-\|s\|_1)$ gives the exact identity
\begin{equation}\label{eq:decomp}
\begin{aligned}
 E-\Lrig={}&\Wtot+55\bigl(L_2(f-p)-\lambda\bigr)
       +55\bigl(\|s\|_1-s\cdot y\bigr)
       +55\sum_{b\notin\mathrm{ORD}}B_b,\\
 \Wtot:={}&55\sum_{b\in\mathrm{ORD}}B_b .
\end{aligned}
\end{equation}
On separated configurations each of the last three terms is nonnegative.

\subsection{\texorpdfstring{The score polynomial $W$}{The score polynomial W}}\label{sec:W}
For each ordinary block $b\in\mathrm{ORD}$ let $H_b=\sum_{j:\,b(j)=b}\widetilde U_{j}\widetilde G_{j}\widetilde U_{j}^{\mathsf T}$ (a sum over its pieces, with integer representatives $\widetilde U_j,\widetilde G_j$ of the compressed pieces), $\hat G_b=2^{-200}H_b$ and $D=100\cdot2^{200}$. With $V_b(z)$ the monomial vector of the block and $w_b$ its weight, set $q_b(z)=w_b(z)\,V_b(z)^{\mathsf T}\hat G_bV_b(z)$ and $\tilde q_b=D\,q_b$. The three weights are
\[
 w=1,\qquad w=1-t_{01}^2-t_{02}^2-t_{12}^2+2t_{01}t_{02}t_{12},\qquad w=(t_{01}+1)(73/100-t_{01}).
\]
Define
\begin{equation}\label{eq:W}
 W(z)=\frac{1}{144\,D}\sum_{\pi\in\Sym_4}\sum_{b\in\mathrm{ORD}}\tilde q_b(\pi z),
\end{equation}
where $\Sym_4$ acts on $z$ through the vertices of the quadruple. Then $W$ is $\Sym_4$-invariant, has degree $18$ and $134{,}596$ monomials, with integer coefficients after multiplication by $144\cdot100\cdot2^{200}$.

\begin{lemma}[Slack budget]\label{lem:nslack}
Let $X$ be separated and $A\subset\{0,\dots,10\}$ a $4$-subset with complement $Y$ ($7$ points). Define
\[
 \Wtot(X)=\sum_{|Q|=4}W(z(Q)),\qquad S_A(Y)=\sum_{\substack{|Q|=4\\|Q\cap A|\ge2}}W(z(Q)).
\]
Then $0\le W(z(A))\le S_A(Y)\le\Wtot(X)\le E(X)-\Lrig$. Consequently $E(X)\le\Ucap$ implies $S_A(Y)\le\Ucap-\Lrig\le\epsb$.
\end{lemma}

We write $W(A)$ for $W(z(A))$. The sum $S_A$ has $1+4\cdot7+6\cdot21=155$ terms: $Q=A$, $28$ \emph{unary} terms with $|Q\cap A|=3$, and $126$ \emph{pair} terms with $|Q\cap A|=2$. For $y\in\Sph$ the \emph{unary function} is $u_A(y)=\sum_{T\subset A,|T|=3}W(z(T\cup\{y\}))$, so $S_A(Y)=W(A)+\sum_{y\in Y}u_A(y)+(\text{pair terms})$.

\begin{proof}
(1) $W\ge0$ on separated quadruples. Each $G_j$ is positive definite (Bareiss), so $UGU^{\mathsf T}\succeq0$ for any real $U$. The weights are nonnegative on realizable quadruples: the middle one is a Gram determinant, the last is nonnegative for $t_{01}\in[-1,73/100]$. Averaging over $\Sym_4$ preserves nonnegativity, and no division occurs at degenerate triples or antipodal pairs.

(2) Normalization. The average over the $7920$ ordered distinct $4$-tuples of the ordinary terms equals $\sum_{b\in\mathrm{ORD}}B_b=\Wtot/55$, because each unordered quadruple has $24$ orderings and $55/7920=1/144$. (The face reduction uses $8$ fourth indices per ordered distinct triple: $8/7920=1/990$.) Thus $\Wtot$ as defined via~\eqref{eq:W} coincides with $\Wtot$ in~\eqref{eq:decomp}.

(3) By~\eqref{eq:decomp}, $\Wtot\le E-\Lrig$. (4) $S_A$ is a sum of $155$ of the $330$ nonnegative terms of $\Wtot$, one of which is $W(A)$. (5) $\Ucap-\Lrig\le\epsb$ exactly.
\end{proof}

\begin{remark}
The slack estimate uses the exact decomposition~\eqref{eq:decomp}, including the positivity of its individual terms.
\end{remark}

\section{\texorpdfstring{Proposition (B), II: the $k=2$ frame and transport}{Proposition (B), II: the k=2 frame and transport}}\label{sec:frame}

The two marked pairs provide a frame with five degrees of freedom after orthogonal transformations are removed. Lemma~\ref{lem:domain} places every such frame in the coordinate box $\FD$. A group $G$ of order $16$ transports inequalities between frame regions, and reference boxes $\Bone\subset\Bzp$ describe the region near the candidate frame.

From now on $X$ is separated and $k=2$, with marked pairs $\{a,a'\}$ and $\{b,b'\}$. Fix a pair-compatible labelling. The \emph{frame} is $A=(a,a',b,b')$ and the \emph{completion} $Y$ consists of the other seven points. Throughout, $A\cup Y$ denotes the configuration with all eleven labelled positions; separation is tested at every pair of unequal labels. By $\Sym_4$-invariance of $W$, the quantities $W(A)$ and $S_A(Y)$ depend only on the sets $A$, $Y$ and the Gram matrix.

\subsection{Gauge}
For $x=(\alpha,p_x,p_n,q_x,q_n)\in\R^5$ put
\begin{gather*}
 u=(0,\sin\alpha,\cos\alpha),\qquad v=(0,-\sin\alpha,\cos\alpha),\\
 \nu=(0,\cos\alpha,-\sin\alpha),\qquad\nu'=(0,-\cos\alpha,-\sin\alpha),\\
 p=p_xe_x+p_n\nu,\qquad q=q_xe_x+q_n\nu',\qquad c_p=\sqrt{1-\|p\|^2},\qquad c_q=\sqrt{1-\|q\|^2},
\end{gather*}
and define the frame
\[
 A(x)=(a,a',b,b')=(p+c_pu,\ p-c_pu,\ q+c_qv,\ q-c_qv).
\]
Note $u\cdot v=\cos2\alpha$. Let $\mathrm{RP}=177/2500$; then $\mathrm{RP}^2\ge1/200$.

\begin{definition}[Ambient gauge domain]\label{def:ambient}
$\Omega:=\{x=(\alpha,p_x,p_n,q_x,q_n)\in\R^5:\ p_x^2+p_n^2\le1/200,\ q_x^2+q_n^2\le1/200\}$, with $\alpha\in\R$ arbitrary. On $\Omega$ the square roots $c_p,c_q$ are real and at least $\sqrt{199/200}>0$, so $A(x)$ is a well-defined $4$-tuple of unit vectors.
\end{definition}

\begin{definition}
The \emph{frame domain} is $\FD=[231/625,3003/2500]\times[0,\mathrm{RP}]^2\times[-\mathrm{RP},\mathrm{RP}]^2$, in the coordinate order $(\alpha,p_x,p_n,q_x,q_n)$. A point $x\in\FD$ is \emph{admissible} if $x\in\Omega$, i.e.\ $p_x^2+p_n^2\le1/200$ and $q_x^2+q_n^2\le1/200$. The boxes $\FD$, $\Bone$, $\Bzp$ below are boxes in $\R^5$; whenever frame coordinates range over a region $R$ below, they are understood to lie in $R\cap\Omega$.
\end{definition}

\begin{lemma}[Frame coordinates]\label{lem:domain}
Let $X$ be separated with $k=2$, $p=(a+a')/2$, $q=(b+b')/2$, $u=(a-a')/|a-a'|$, $v=(b-b')/|b-b'|$. Then
\begin{enumerate}
\item[(i)] $|p|^2,|q|^2\le1/200$;
\item[(ii)] $|u\cdot v|\le147/199$;
\item[(iii)] there exist $Q\in\OO$, a pair-compatible relabelling, and an admissible $x\in\FD$ such that the frame of $QX$ is $A(x)$.
\end{enumerate}
\end{lemma}

\begin{proof}
(i) Since $|a|=|a'|=1$, $p\perp(a-a')$; write $a=p+c_pu$, $a'=p-c_pu$. Then $a\cdot a'=2|p|^2-1\le-99/100$, so $|p|^2\le1/200$; similarly for $q$.

(ii) One has $a\cdot b+a'\cdot b'=2p\cdot q+2c_pc_q\,u\cdot v$ and $a\cdot b'+a'\cdot b=2p\cdot q-2c_pc_q\,u\cdot v$. Separation applied to the larger of the two gives $p\cdot q+c_pc_q|u\cdot v|\le73/100$. Since $p\cdot q\ge-1/200$ and $c_pc_q\ge199/200$, $|u\cdot v|\le(73/100+1/200)/(199/200)=147/199<1$.

(iii) By (ii), $u\ne\pm v$. Put $z_0=(u+v)/|u+v|$, $y_0=(u-v)/|u-v|$, $x_0=y_0\times z_0$, a positively oriented orthonormal basis. In it $u=(0,\sin\alpha,\cos\alpha)$ and $v=(0,-\sin\alpha,\cos\alpha)$ with $\alpha\in(0,\pi/2)$ and $\cos2\alpha=u\cdot v$. By (ii), $\alpha$ lies in $[\tfrac12\arccos(147/199),\ \tfrac\pi2-\tfrac12\arccos(147/199)]\approx[0.369833,1.200963]$, which is contained in $[231/625,3003/2500]$. Since $p\perp u$, $p=p_xe_x+p_n\nu$, and likewise $q=q_xe_x+q_n\nu'$. Finally the reflection $\operatorname{diag}(-1,1,1)$ sends $(p_x,q_x)\mapsto(-p_x,-q_x)$, and the rotation $\operatorname{diag}(1,-1,-1)$ together with the endpoint swaps $a\leftrightarrow a'$, $b\leftrightarrow b'$ sends $(p_n,q_n)\mapsto(-p_n,-q_n)$; together they achieve $p_x,p_n\ge0$ while preserving both disks.
\end{proof}

\begin{remark}
The representative exists up to $\OO$ (the first reflection is improper) and the permitted endpoint permutations; the same orthogonal map is applied to all eleven points, which preserves energy, separation, $d$ and $S_A$. Without separation the lemma is false: there is a configuration with $|u\cdot v|=12/13$. Exact antipodality within a marked pair causes no difficulty (then the midpoint is $0$ while the difference axis is still defined), and the closed condition $t_{ij}\le73/100$ suffices.
\end{remark}

\subsection{The transport group}
\begin{lemma}[Frame symmetries]\label{lem:transport}
Let $G$ be the group generated by
\begin{align*}
 s_1&:(\alpha,p_x,p_n,q_x,q_n)\mapsto(\alpha,-p_x,p_n,-q_x,q_n),\\
 s_3&:(\alpha,p_x,p_n,q_x,q_n)\mapsto(\alpha,p_x,-p_n,q_x,-q_n),\\
 s_2&:(\alpha,p_x,p_n,q_x,q_n)\mapsto(\alpha,q_x,q_n,p_x,p_n),\\
 \tau&:(\alpha,p_x,p_n,q_x,q_n)\mapsto(\pi/2-\alpha,-p_x,p_n,-q_x,-q_n).
\end{align*}
Then $|G|=16$, $G$ maps $\Omega$ to itself, and for each $g\in G$ there are $Q_g\in\OO$ and a pair-compatible permutation $\pi_g$ of the four frame slots with
\[
 A(gx)[j]=Q_g\,A(x)[\pi_g(j)]\qquad\text{for all }x\in\Omega\text{ and all }j.
\]
On generators (zero-based slot permutations):
\[
\begin{array}{lll}
 s_1:& Q=\operatorname{diag}(-1,1,1), & \pi=(0,1,2,3)\\
 s_3:& Q=\operatorname{diag}(1,-1,-1), & \pi=(1,0,3,2)\\
 s_2:& Q=\operatorname{diag}(1,-1,1), & \pi=(2,3,0,1)\\
 \tau:& Q=\left(\begin{smallmatrix}-1&0&0\\0&0&-1\\0&-1&0\end{smallmatrix}\right), & \pi=(1,0,2,3)
\end{array}
\]
with $Q_{gh}=Q_gQ_h$ and $\pi_{gh}(j)=\pi_h(\pi_g(j))$.
\end{lemma}

\begin{remark}[How the identity is read]
Write $s=\sin\alpha$, $c=\cos\alpha$. Under a generator, the sine and cosine of the new angle are $\pm s$ or $\pm c$ (for $\tau$, $\sin(\pi/2-\alpha)=c$ and $\cos(\pi/2-\alpha)=s$). Each generator maps each disk coordinate pair $(p_x,p_n)$, $(q_x,q_n)$ to itself up to signs, or swaps the two pairs ($s_2$), so it preserves or swaps $\|p\|$ and $\|q\|$; since $c_p,c_q$ are the positive square roots on $\Omega$, the new square roots are $c_p$ or $c_q$. After this substitution both sides of the identity are polynomials in $(s,c,c_p,c_q,p_x,p_n,q_x,q_n)$, and they agree modulo $s^2+c^2=1$; this is what is checked symbolically. Hence the identity holds at every real $x\in\Omega$.
\end{remark}

Applying $Q_g$ to all eleven points preserves the Gram matrix up to relabelling (hence separation and energy), the slack $S_A$ (by $\Sym_4$-invariance of $W$, relabelling the frame endpoints permutes the $155$ retained quadruples), and $d$. The group preserves $\Omega$ but \emph{not} the chamber $\FD$. Its subgroup $H:=\langle s_1,s_2\rangle=\{I,s_1,s_2,s_1s_2\}$ fixes $\xpin$ (Section~\ref{sec:boxes}) and is used for the annulus.

\begin{corollary}[Transport of complete configurations]\label{cor:transport}
Let $g\in G$, $x\in\Omega$, and let $Y$ be a $7$-point set. The map
\[
 \bigl(A(x),Y\bigr)\longmapsto\bigl(A(gx),\,Q_gY\bigr),
\]
with the frame relabelled by $\pi_g$, is the restriction of the orthogonal map $Q_g$ applied to all eleven points. It preserves energy, separation, the slack $S_A$ and the orbit distance $d(\cdot,\Pstar)$. Consequently, let $\Phi(x)$ be a property of the form ``for every $Y$ with $A(x)\cup Y$ separated and $S_{A(x)}(Y)\le\epsb$, $\Psi(d(A(x)\cup Y,\Pstar))$''. If $\Phi$ holds on $C\cap\Omega$ for a region $C\subseteq\R^5$ and $P$ is a rational box with $g^{-1}(P)\subseteq C$, then $\Phi$ holds on $P\cap\Omega$.
\end{corollary}

\begin{proof}
By Lemma~\ref{lem:transport}, $A(gx)=Q_g\,A(x)\circ\pi_g$, so $A(gx)\cup Q_gY=Q_g(A(x)\cup Y)$ as configurations, up to relabelling. Energy, separation and $d$ are invariant under $\OO\times\Sym_{11}$, and $S_A$ is invariant because $W$ is $\Sym_4$-invariant and relabelling the frame endpoints permutes the $155$ retained quadruples. For $x\in P\cap\Omega$ put $x'=g^{-1}x\in C\cap\Omega$; a completion $Y$ of $A(x)$ corresponds to the completion $Q_g^{-1}Y$ of $A(x')$ with the same separation, slack and orbit distance, so $\Phi(x')$ gives $\Phi(x)$.
\end{proof}

Membership $g^{-1}(P)\subseteq C$ is only ever established by the exact inverse-inclusion test of Section~\ref{sec:boxes}; outward enclosures of images are never used as membership certificates.

\subsection{Reference boxes}\label{sec:boxes}
Let
\begin{align*}
 \xpin&=\Bigl(\frac{138445577629}{2^{37}},\ 0,\ \frac{24304014257}{2^{40}},\ 0,\ \frac{24304014257}{2^{40}}\Bigr)\\
 &\approx(1.0073242,\,0,\,0.0221044,\,0,\,0.0221044),
\end{align*}
and, with half-widths $r=(r_0,\dots,r_4)=(303/10000,\,3/100,\,303/10000,\,3/100,\,303/10000)$,
\[
 \Bone=\xpin+[-1/100,1/100]^5,\qquad \Bzp=\xpin+\prod_{k=0}^4[-r_k,r_k]\qquad(\text{both closed}).
\]
For $s=(s_0,\dots,s_4)\in\{-1,0,1\}^5\setminus\{0\}$ let $B_s$ be the closed box which, relative to $\xpin$, is $[-1/100,1/100]$ on axis $k$ if $s_k=0$ and $s_k\cdot[1/100,r_k]$ otherwise. These $242$ boxes satisfy
\[
 \textstyle\bigcup_{s\ne0}B_s=\Bzp\setminus\interior(\Bone),
\]
including $\partial\Bone$. The boxes $\Bone$, $\Bzp$ extend outside the chamber $p_x,p_n\ge0$; they are considered on their intersections with $\Omega$. Writing $\xpin=(a_0,0,b_0,0,b_0)$, the images of $\Bzp$ and $\Bone$ under $G$ are the four boxes with the same half-widths centred at
\[
 (a_0,0,b_0,0,b_0),\ (a_0,0,-b_0,0,-b_0),\ (\pi/2-a_0,0,b_0,0,-b_0),\ (\pi/2-a_0,0,-b_0,0,b_0).
\]
A rational box $P$ is accepted as satisfying $g^{-1}(P)\subseteq C$ only by an exact inverse-inclusion test (exact rationals, plus strict Arb separation for comparisons involving $\pi/2$); outward enclosures are never accepted as transported regions.

\section{Proposition (B), III: the weighted capacity lemma}\label{sec:slack}

This section provides the tool that excludes frames. The weighted capacity lemma (Lemma~\ref{lem:capacity}) combines certified lower bounds on $W$ and on the unary function $u_A$ with the fact that a separated configuration has at most one point in each narrow cone. Its conclusion is the property $\mathrm{Slack}$, $S_A\ge\Tthr>\epsb$, which by Lemma~\ref{lem:nslack} is incompatible with $E\le\Ucap$. Every frame exclusion in Section~\ref{sec:cover} is an instance of this lemma.

\begin{definition}
Let $R$ be a closed region of frame coordinates. \emph{$\mathrm{Slack}$ holds on $R$} if for every $x\in R$ and every $7$-point $Y$ with $A(x)\cup Y$ separated, $S_{A(x)}(Y)\ge\Tthr$.
\end{definition}

By Lemma~\ref{lem:nslack}, $\mathrm{Slack}$ on $R$ is incompatible with $E\le\Ucap$ for frames in $R$, since $\Tthr>\epsb$. Nonnegativity of $W$ gives $u_A\ge0$ and $S_A(Y)\ge W(A)+\sum_{y\in Y}u_A(y)$; the argument applies to every separated completion.

\emph{Capacity-one cones.} For a vector $m\ne0$ and $\kappa>0$ let $C(m)=\{w:m\cdot w\ge\kappa|m||w|\}$. Throughout, $\kappa=\sqrt{22/25}$. Two unit vectors $y,y'$ in one such cone satisfy $y\cdot y'\ge2\kappa^2-1=19/25>73/100$, so a separated configuration has at most one point in each cone.

\begin{lemma}[Weighted capacity]\label{lem:capacity}
Let $R$ be a closed frame region and $w\ge0$ a number with $W(A(x))\ge w$ for all $x\in R$. Suppose the sphere $\Sph$ is covered by finitely many closed patches $P$, each with one of the following labels, valid for all $x\in R$ and $y\in P$:
\begin{itemize}
\item[S] (separation) some point $a$ of $A(x)$ satisfies $a\cdot y>73/100$;
\item[U] (escape) either $a\cdot y>73/100$ for some point $a$ of $A(x)$, or $u_{A(x)}(y)\ge\Tthr-w$ (pointwise; the alternative may vary with $(x,y)$);
\item[G$_g$] (group $g$) $P\subseteq C(m_g)$ for an axis $m_g\ne0$, and $u_{A(x)}(y)\ge a_g$ for a number $a_g\ge0$.
\end{itemize}
Let $\mathcal G$ be the set of groups that carry G patches. If $|\mathcal G|\ge7$, assume
\[
 w+\min_{J\subseteq\mathcal G,\ |J|=7}\ \sum_{g\in J}a_g\ \ge\ \Tthr .
\]
Then $\mathrm{Slack}$ holds on $R$.
\end{lemma}

\begin{proof}
Let $x\in R$ and let $Y$ complete $A(x)$ to a separated configuration. No point of $Y$ lies in an S patch. We distinguish two cases.
\begin{itemize}
\item[(U)] Some $y\in Y$ lies in a U patch. Then $u_A(y)\ge\Tthr-w$, and $S_A\ge W(A)+u_A(y)\ge\Tthr$; no group count enters.
\item[(G)] Otherwise, all seven points lie in G patches. Assign each point one qualifying group. Two points with the same group would lie in one cone, contradicting capacity one, so the assignment is injective and uses seven distinct groups; overlapping cones do no harm. This is impossible if $|\mathcal G|\le6$. Otherwise $S_A\ge W(A)+\sum_{y}u_A(y)\ge w+\sum_{g\in J}a_g\ge\Tthr$ for the set $J$ of seven groups used.\qedhere
\end{itemize}
\end{proof}

\begin{lemma}[Restriction]\label{lem:restrict}
A patch label proved for all $x$ in a region $R'$ remains valid for all $x$ in a subregion $R\subseteq R'$. An escape label proved on $R'$ with threshold $\Tthr-w'$ is a valid escape label on $R$ for the value $w$ used on $R$ provided $w'\le w$; this comparison is checked exactly whenever an inherited label is used.
\end{lemma}

\begin{proof}
Immediate: $u\ge\Tthr-w'\ge\Tthr-w$.
\end{proof}

All slack certificates of the frame cover are instances of Lemma~\ref{lem:capacity}, with patches inherited from ancestor regions through Lemma~\ref{lem:restrict}:

\begin{corollary}\label{lem:closedw}
\emph{(Score exclusion.)} If $W(A(x))\ge\Tthr$ for all $x$ in a closed rational box $R$, then $\mathrm{Slack}$ holds on $R$. (Take $w=\Tthr$: then $S_A\ge W(A)\ge\Tthr$ directly.)
\end{corollary}

\begin{corollary}\label{lem:unary}
\emph{(Unary cells.)} Lemma~\ref{lem:capacity} with $w=0$, escape threshold $\Tthr$, all $a_g=0$ and at most six groups: $\mathrm{Slack}$ follows from capacity alone.
\end{corollary}

\begin{corollary}\label{lem:joint}
\emph{(Weighted cells.)} Lemma~\ref{lem:capacity} with $w=\max(W_c(R),0)$ for a certified lower bound $W_c(R)$, positive group thresholds $a_g=\max(t_g,0)$ certified on $R$, and optionally additional \emph{auxiliary} groups: capacity-one cones with axes $(\pm29/50,0,81/100)$ and threshold $0$. A group for which only nonnegativity is available receives threshold $0$ and remains in the occupancy count.
\end{corollary}

\begin{remark}
Occupancy sums above $\Tthr$ that are reported for individual regions bound only the all-in-group alternative; the universal certified bound on each closed region is $\Tthr$.
\end{remark}

\section{\texorpdfstring{Proposition (B), IV: recognition near $\Pstar$}{Proposition (B), IV: recognition near P*}}\label{sec:recog}

\begin{figure}[ht]
\centering
\input{figs/charts.tex}
\caption{The seven final charts $C_j(0)$ (filled) and the extended charts $C^{\mathrm{ext}}_j(0)$ (dotted outlines) at the reference frame $h=0$, that is, for the frame $A(\xpin)$, drawn together with the points of $\Pstar$. (a) View from azimuth $80^\circ$ and elevation $35^\circ$; (b) view from the opposite direction. Each panel shows only the points and charts on its visible hemisphere. The chart about $p_0$ has $\mathrm{cap}_0=16/100$; the other six have $\mathrm{cap}_j=6/100$. The four frame points of $A(\xpin)$ coincide, to plotting accuracy, with the endpoints of the marked pairs of $\Pstar$ (vermilion). Lemma~\ref{lem:cov1} shows that when the slack is at most $\epsb$, each of the seven remaining points lies in exactly one final chart. The chart boundaries are the images of the squares $|z|_\infty=\mathrm{cap}_j$ and $|z|_\infty=2\,\mathrm{cap}_j$ under the chart maps $z\mapsto y_j(0,z)$, computed from the fixed rational chart data and rounded for this illustration.}\label{fig:charts}
\end{figure}
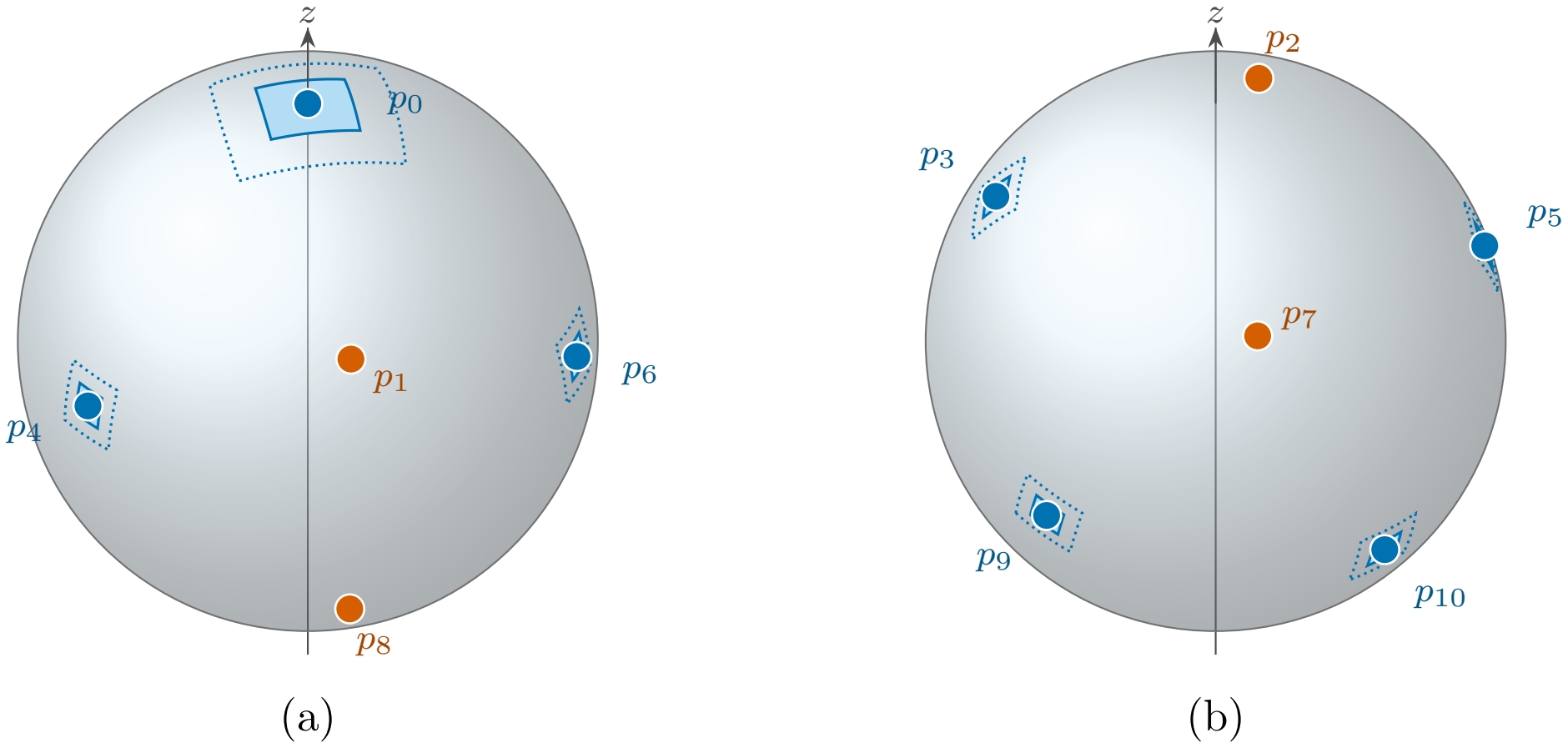

This section treats frames in the box $\Bone$, which is centred at $\xpin$, a fixed dyadic approximation of the gauge coordinates of the frame of $\Pstar$. Exclusion by $\mathrm{Slack}$ is impossible at the frame of $\Pstar$, since $E(\Pstar)\le\Ucap$ and hence, by Lemma~\ref{lem:nslack}, its slack is at most $\epsb<\Tthr$. Instead, Lemma~\ref{lem:b1} shows that the slack budget forces the configuration close to $\Pstar$. First the seven remaining points are forced into seven reference charts (Lemma~\ref{lem:cov1}; see Figure~\ref{fig:charts}); then an exact quadratic certificate bounds the orbit distance (Lemma~\ref{lem:tube}).

\begin{lemma}[Recognition]\label{lem:b1}
Let $x\in\Bone$ and let $Y$ be a $7$-point completion such that $A(x)\cup Y$ is separated and $S_{A(x)}(Y)\le\epsb$. Then $d(A(x)\cup Y,\Pstar)^2<38685/10^6<1/25$.
\end{lemma}
Lemma~\ref{lem:b1} follows from Lemmas~\ref{lem:cov1} and~\ref{lem:tube}.

\subsection{Reference charts}
For $j=0,\dots,6$ (matching template labels $0,3,4,5,6,9,10$ of $\Pstar$) and $h=x-\xpin\in[-1/100,1/100]^5$, the chart map is
\[
 y_j(h,z)=\frac{w}{|w|},\qquad w=p_j+T_j(K_jh+z),\qquad z\in\R^2,
\]
with the following fixed rational data:
\begin{itemize}
\item $p_j\in\mathbb Q^3$ is a fixed dyadic approximation to the corresponding point of $\Pstar$ (not exactly a unit vector);
\item $T_j\in\mathbb Q^{3\times2}$ is a fixed dyadic approximation to a tangent basis at $p_j$. It is not exactly orthonormal (slots $1$--$6$) and not exactly tangent, $p_j^{\mathsf T}T_j\ne0$ (slots $1$--$4$). The $3\times3$ matrix $M_j:=[p_j,T_j]$ is invertible;
\item $K_j\in\mathbb Q^{2\times5}$ is a rounded first-order response matrix.
\end{itemize}
Every estimate below carries the corrections for $|p_j|\ne1$, $T_j^{\mathsf T}T_j\ne I$ and $p_j^{\mathsf T}T_j\ne0$. With $\mathrm{cap}_0=16/100$, $\mathrm{cap}_j=6/100$ ($j\ge1$) and $Z_j=2\,\mathrm{cap}_j$, define the \emph{final} and \emph{extended} charts
\[
 C_j(h)=\{y_j(h,z):|z|_\infty\le\mathrm{cap}_j\},\qquad C^{\mathrm{ext}}_j(h)=\{y_j(h,z):|z|_\infty\le Z_j\}.
\]
Equivalently, $y\in C_j(h)$ if and only if $b=M_j^{-1}y$ has $b_0>0$ and $|(b_1,b_2)/b_0-K_jh|_\infty\le\mathrm{cap}_j$; indeed then $y=b_0M_j(1,K_jh+z)=b_0w$ with $z=(b_1,b_2)/b_0-K_jh$.

\begin{lemma}[Chart assignment]\label{lem:cov1}
Under the hypotheses of Lemma~\ref{lem:b1}, $Y$ occupies the seven final charts bijectively: there is a unique bijection $\pi:\{0,\dots,6\}\to Y$ with $\pi(j)\in C_j(h)$.
\end{lemma}

\begin{proof}
Let $y\in Y$. Since every term of $S_A$ is nonnegative, $u_A(y)\le W(A)+u_A(y)\le S_A\le\epsb$.

\emph{Step 1: $y$ lies in an extended chart.} The six closed gnomonic cube faces cover $\Sph$, and each is tiled exactly by dyadic patches. Each patch carries one of the following labels, either for all $h$ with $\xpin+h\in\Bone$ or, for four patches, separately on each of the $32$ closed half-cells of $\Bone$ (which cover $\Bone$):
S (some frame point $a$ has $a\cdot y>73/100$ on the whole patch, uniformly in $h$),
U ($u_A\ge\tfrac{21}{20}\epsb$ on the patch, uniformly in $h$), or
IN$_j$ ($b_0>0$ and $|z|_\infty\le Z_j$ at the four corners of the patch, for every $h$ in the region). Since $z$ is linear-fractional in the patch coordinates and $b_r/b_0$ at a convex combination of corners is a positive-weighted average of the corner values, the corner test proves IN$_j$ on the whole patch. A separated $y$ cannot lie in an S patch, and $u_A(y)\le\epsb<\tfrac{21}{20}\epsb$ excludes U. So $y\in C^{\mathrm{ext}}_j(h)$ for some $j$.

\emph{Step 2: chart-annulus exclusion.} For slots $0,1,5$ the closed annuli $\Bone\times\bigl([-Z_j,Z_j]^2\setminus(-\mathrm{cap}_j,\mathrm{cap}_j)^2\bigr)$ are tiled exactly by leaves (half-cell of $\Bone$ $\times$ $z$-box), every one of which satisfies $u_A(y_j(h,z))\ge\tfrac{21}{20}\epsb$. Slots $2,3,4$ and $6$ follow from slots $1$ and $5$ by exact $C_{2v}$ maps, since the threshold is constant and the annuli agree. Hence $z$ is not in the closed annulus, so $|z|_\infty<\mathrm{cap}_j$ and $y\in C_j(h)$.

\emph{Step 3: capacity.} For $|z|_\infty\le\mathrm{cap}_j$ one has $|T_jz|^2\le\bar\lambda(T_j^{\mathsf T}T_j)\,2\mathrm{cap}_j^2=:r_j^2$ and $|w_0|^2\ge n_{2j}$, $w_0=p_j+T_jK_jh$, uniformly on $\Bone$ (exact rationals). Every point of $C_j(h)$ lies within angle $\arcsin(r_j/|w_0|)$ of $w_0$, so the chord diameter of $C_j(h)$ is at most $2r_j/|w_0|$, and the strict rational test $4r_j^2<(54/100)\,n_{2j}$ gives diameter $<\sqrt{0.54}$ (the diameters are at most $0.4526$ for slot $0$ and $0.1698$ for the others). Two separated points satisfy $|y-y'|^2=2-2y\cdot y'\ge0.54$, so each chart holds at most one point of $Y$.

\emph{Step 4: disjointness.} For $j\ne k$ the angle between the chart centres exceeds the sum of the angular radii, uniformly on $\Bone$ (Arb; minimum cosine gap $\approx0.391818$), so the closed charts are pairwise disjoint.

\emph{Step 5.} Each point of $Y$ lies in exactly one chart, and no chart holds two points; seven points and seven charts give a unique bijection.
\end{proof}

Let $\mathcal H=[-1/100,1/100]^5$, $c_0=4/25$ and $c_j=3/50$ ($j=1,\dots,6$); thus $c_j=\mathrm{cap}_j$. Let $\iota:(a,a',b,b')\mapsto(1,7,2,8)$ and $\iota':j\mapsto(0,3,4,5,6,9,10)_j$, and for a configuration $X$ consisting of $A(\xpin+h)$ and one point $y_j$ in each slot put
\[
 D_{\mathrm{id}}(X):=\sum_k|a_k(\xpin+h)-p^*_{\iota(k)}|^2+\sum_j|y_j-p^*_{\iota'(j)}|^2 ,
\]
the squared distance for this labelling.

\emph{Normalized coordinates.} Put $v=(v_h,v_{z_0},\dots,v_{z_6})\in[-1,1]^{5+7\cdot2}=[-1,1]^{19}$ with $h=v_h/100$ and $z_j=\mathrm{cap}_j\,v_{z_j}$. The quadratic $q_W$ below depends on $v_h$ only; the quadratic $q_{u_j}$ depends on the seven coordinates $(v_h,v_{z_j})$.

\emph{The distance majorant.} In unnormalized variables,
\begin{equation}\label{eq:dbar}
 \bar D(h,z)=h^{\mathsf T}M_{f,h}\,h+c_{\mathrm{frame}}+\sum_{j=0}^{6}(1+\nu_j)\,\|K_jh+z_j\|^2+c_{\mathrm{slot}},
\end{equation}
with exact rationals $M_{f,h}$ ($5\times5$, eigenvalues $\approx2.095,2.095,2.133,2.133,4.265$), $\nu_j\approx10^{-9}$, $c_{\mathrm{frame}}\approx1.09\cdot10^{-14}$ and $c_{\mathrm{slot}}\approx1.43\cdot10^{-14}$. That $D_{\mathrm{id}}\le\bar D$ on the hypotheses of the lemma is proved as follows; the parameter $\eta=10^{-9}$ splits squares, $|u+w|^2\le(1+\eta)|u|^2+(1+1/\eta)|w|^2$.
\begin{itemize}
\item \emph{Frame terms.} By the mean-value theorem $a_k(\xpin+h)-a_k(\xpin)=\bar J_kh$ with $\bar J_k$ in the interval Jacobian over the $h$-box. Writing $\bar J=J_m+E$ with $|E_{il}|\le R_{il}$, Cauchy--Schwarz gives $|\bar Jh|^2\le(1+t)|J_mh|^2+(1+1/t)\,h^{\mathsf T}\operatorname{diag}(c_l)h$ for every $t>0$, where $c_l=\sum_ir_iR_{il}$ and $r_i=\sum_lR_{il}$. It is verified by an exact $LDL^{\mathsf T}$ test that $M_{f,h}$ dominates $(1+\eta)$ times this matrix for some $t$, and, in Arb against the certified candidate, that $c_{\mathrm{frame}}\ge(1+1/\eta)\sum_k|a_k(\xpin)-p^*_{\iota(k)}|^2$.
\item \emph{Slot terms.} With $P_j=p_j/|p_j|$ and $\zeta=K_jh+z_j$, one has $|y_j-P_j|^2\le\|T_j\|^2|\zeta|^2/(|p_j|-|P_j^{\mathsf T}T_j|\,\zeta_{\max})^2$, which accounts for the normalization, for $|p_j|\ne1$ and for $p_j^{\mathsf T}T_j\ne0$. Hence, by the splitting inequality, $|y_j-p^*_{\iota'(j)}|^2\le(1+\eta)\|T_j\|^2|\zeta|^2/\mathrm{den}_j^2+(1+1/\eta)|P_j-p^*_{\iota'(j)}|^2\le(1+\nu_j)|\zeta|^2+(1+1/\eta)|P_j-p^*_{\iota'(j)}|^2$, where $\mathrm{den}_j=|p_j|-|P_j^{\mathsf T}T_j|\,\zeta_{\max}>0$ and one verifies $\nu_j\ge(1+\eta)\|T_j\|^2/\mathrm{den}_j^2-1$, and $c_{\mathrm{slot}}$ bounds the sum of the last terms (Arb, against the certified candidate).
\end{itemize}

\begin{lemma}[Underestimator lemma]\label{lem:underest}
For every $h\in\mathcal H$,
\[
 W(A(\xpin+h))\ge\epsb\bigl(q_W(100h)-3/2\bigr).
\]
For every $j=0,\dots,6$, $h\in\mathcal H$ and $z\in[-c_j,c_j]^2$,
\[
 u_{A(\xpin+h)}(y_j(h,z))\ge\epsb\bigl(q_{u_j}(100h,z/c_j)-3/2\bigr).
\]
Here $q_W$ and $q_{u_j}$ are explicit rational quadratics in the normalized coordinates.
\end{lemma}

\begin{proof}
Branch and bound on a closed cover of $177$ leaves for the four representatives ($W$: $2$; $u_0$: $40$; $u_1$: $66$; $u_5$: $69$), each leaf verified by an order-$6$ Taylor model followed, where needed, by an exact polynomial sub-box search with outward-rounded radii. The leaves tile the domains exactly (checked by exact rational containment, shape, volume and pairwise-overlap tests). Slots $2,3,4$ are images of slot $1$, and slot $6$ of slot $5$, under exact $C_{2v}$ maps; these symmetry identities concern the functions and the quadratics and do not depend on the shift.
\end{proof}

\begin{lemma}[Distance bound]\label{lem:tube}
Let $h\in\mathcal H$ and $z_j\in[-c_j,c_j]^2$ ($j=0,\dots,6$), and let $X$ be the eleven-point configuration consisting of $A(\xpin+h)$ and one point $y_j(h,z_j)$ for each slot. If $X$ is separated and $S_A\le\epsb$, then
\[
 d(X,\Pstar)^2\le D_{\mathrm{id}}(X)\le\bar D(h,z)\le\frac{1+\beta+32/5}{1000}<\frac{38685}{10^6}<\frac1{25},
\]
where $\beta$ is the rational of the certificate below.
\end{lemma}

\begin{proof}
(1) $d^2\le D_{\mathrm{id}}$ because $d$ is a minimum over $\OO\times\Sym_{11}$, and $D_{\mathrm{id}}\le\bar D$ as shown above.

(2) $S_A\ge W(A)+\sum_ju_A(y_j)$, dropping the nonnegative pair terms. With Lemma~\ref{lem:underest} and $S_A\le\epsb$ this gives $\sum_f\bigl(q_f(v)-3/2\bigr)\le1$, the sum running over the eight functions $f\in\{W,u_0,\dots,u_6\}$.

(3) \emph{Exact certificate.} There are a rational $\beta$, rationals $\mu_k\ge0$ and a $20\times20$ rational matrix $M$ with
\[
 \sum_f\bigl(q_f(v)-7/10\bigr)-\Lambda\,\bar D(v)+\beta=(1,v)^{\mathsf T}M(1,v)+\sum_{k=1}^{19}\mu_k(1-v_k^2),\qquad\Lambda=1000,
\]
identically in $v$, where $M\succ0$ is verified by an exact $LDL^{\mathsf T}$ factorization with strict pivots. Since each shift enters only the constant entry of $M$, the same identity holds with every $-7/10$ replaced by $-3/2$ and $\beta$ replaced by $\beta+8\cdot\tfrac45=\beta+\tfrac{32}5$. On $[-1,1]^{19}$ the right-hand side is nonnegative, so $\Lambda\bar D\le\sum_f(q_f-3/2)+\beta+32/5\le1+\beta+32/5$. Exactly, $(1+\beta+32/5)/1000<38685/10^6$ (its value is $\approx0.0386847004$).
\end{proof}

\begin{proof}[Proof of Lemma~\ref{lem:b1}]
By Lemma~\ref{lem:cov1} each point of $Y$ is $y_j(h,z_j)$ for a unique $j$ with $z_j$ inside the cap, which is the hypothesis of Lemma~\ref{lem:tube}.
\end{proof}

\section{Proposition (B), V: the frame-cover theorem}\label{sec:cover}

To complete Proposition~\ref{prop:B}, the regional inequalities must cover every admissible frame. We show that every such frame has the recognition property $\mathrm{Rec}$ of Definition~\ref{def:rec} (Theorem~\ref{prop:cover}). The proof covers $\FD$ by finitely many closed pieces: pieces on which $\mathrm{Slack}$ holds (from the scan tree, the far cells and the near residual), pieces transported from such cells, and four image boxes of $\Bzp$, on which $\mathrm{Rec}$ follows from the annulus lemma and Lemma~\ref{lem:b1}.

\begin{definition}[Recognition property]\label{def:rec}
For $x\in\Omega$, $\mathrm{Rec}(x)$ is the statement: for every $7$-point $Y\subset\Sph$ such that $A(x)\cup Y$ is separated and $S_{A(x)}(Y)\le\epsb$,
\[
 d\bigl(A(x)\cup Y,\Pstar\bigr)^2<\frac{38685}{10^6} .
\]
\end{definition}

$\mathrm{Rec}$ is a property of the form considered in Corollary~\ref{cor:transport}, so it is pulled back through certified inverse inclusions. It holds \emph{vacuously} on every region where $\mathrm{Slack}$ holds, because $\Tthr>\epsb$. It holds \emph{directly} on $\Bone$, by Lemma~\ref{lem:b1}. The annular exclusion and recognition arguments together treat all of $\Bzp$.

\begin{theorem}[Frame cover]\label{prop:cover}
$\mathrm{Rec}(x)$ holds for every admissible $x\in\FD$.
\end{theorem}

The proof is a finite cover of the admissible part of $\FD$ by closed rational pieces of four kinds:
\begin{enumerate}
\item pieces on which $\mathrm{Slack}$ holds (Score exclusion leaves of the scan tree, far cells, near pieces closed by Corollary~\ref{lem:unary});
\item pieces $P$ with $g^{-1}(P)\subseteq C$ for some $g\in G$ and a cell $C$ on which $\mathrm{Slack}$ holds;
\item pieces $P$ with $g^{-1}(P)\subseteq\Bzp$ for some $g\in G$ (four inner image boxes);
\item scan leaves that miss the admissible set (inadmissible).
\end{enumerate}
The ingredients are described in Sections~\ref{sec:scan}--\ref{sec:annulus}, and the proof is completed in Section~\ref{sec:coverproof}.

\subsection{The scan tree}\label{sec:scan}
$\FD$ is tiled by $84$ root boxes ($21$ $\alpha$-slices $\times1\times1\times2\times2$) and refined by exact bisections; each node is reached exactly once. The final tree has $31{,}984$ nodes and $16{,}034$ leaves, classified as follows.

\begin{center}\small
\begin{tabular}{@{}lrl@{}}
\toprule
class & leaves & meaning\\
\midrule
Inadmissible & $1{,}244$ & box misses a disk (exact rational test; disk boundaries not excluded)\\
Score exclusion & $12{,}091$ & $W\ge\Tthr$ on the box (Corollary~\ref{lem:closedw})\\
Remaining & $2{,}699$ & not closed by $W$ ($2{,}390$ far, $309$ near $\Bzp$)\\
\bottomrule
\end{tabular}
\end{center}

\subsection{Far regions}
The $2{,}390$ remaining far leaves are covered by $176$ closed exact cells, on each of which Corollary~\ref{lem:unary} holds. Closed-box intersection with outward enclosures of the four images of $\Bzp$ distinguishes the near region; a leaf touching an enclosure belongs to the near region. Each far leaf lies in exactly one cell. The $176$ cells also cover $176$ of the near leaves; nevertheless all $309$ near leaves are treated again in the next subsection.

\subsection{The near residual}
The $309$ near leaves, minus the interiors of the four inner image boxes of Section~\ref{sec:images}, are covered by $778$ exact closed pieces:
\begin{center}\small
\begin{tabular}{@{}lrl@{}}
\toprule
terminal & pieces & justification\\
\midrule
Unary exclusion & $146$ & contained in one of $47$ certified cells closed by Corollary~\ref{lem:unary}\\
Transported exclusion & $148$ & $g=\tau\circ s_1$, with $g^{-1}(P)\subseteq C$ for a certified unary cell $C$\\
Far-cell fallback & $484$ & contained in one of the $176$ far cells\\
\bottomrule
\end{tabular}
\end{center}
The map $g=\tau\circ s_1$ is the involution $(\alpha,p_x,p_n,q_x,q_n)\mapsto(\pi/2-\alpha,p_x,p_n,q_x,-q_n)$, with orthogonal partner $Q_g(x,y,z)=(x,-z,-y)$ and frame permutation $(1,0,2,3)$. The cover is closed and possibly redundant (pieces may overlap on image boundaries); it is not required to be a partition.

\subsection{Inner image boxes}\label{sec:images}
Write $a_0=138445577629/2^{37}$ and $b_0=24304014257/2^{40}$ (so $\xpin=(a_0,0,b_0,0,b_0)$), and put
\begin{align*}
 I&=[a_0-303/10000,\ a_0+303/10000], & H_0&=[-3/100,3/100],\\
 K_\pm&=[\pm b_0-303/10000,\ \pm b_0+303/10000], & J&=[533172172096151/10^{15},\\
 &&&\phantom{=[}\ 593772172094151/10^{15}].
\end{align*}
In the coordinate order $(\alpha,p_x,p_n,q_x,q_n)$, the four inner image boxes $P$ are
\begin{center}\small
\begin{tabular}{@{}ll@{}}
\toprule
transport element $g$ & inner box $P$ with $g^{-1}(P)\subseteq\Bzp$\\
\midrule
identity & $I\times H_0\times K_+\times H_0\times K_+$\\
$s_3$ & $I\times H_0\times K_-\times H_0\times K_-$\\
$\tau$ & $J\times H_0\times K_+\times H_0\times K_-$\\
$\tau s_3$ & $J\times H_0\times K_-\times H_0\times K_+$\\
\bottomrule
\end{tabular}
\end{center}
Each inclusion $g^{-1}(P)\subseteq\Bzp$ is certified by an exact inverse-inclusion test (exact rationals, with strict Arb comparisons for endpoints involving $\pi/2$). The two unreflected boxes equal their images exactly. For the two reflected ones the $\alpha$-interval of the image is $[\pi/2-a_0-303/10000,\ \pi/2-a_0+303/10000]$, and $J$ is a rational inner approximation of it, shrunk by a margin of $10^{-12}$. The slivers of width about $10^{-12}$ between $J$ and the irrational faces remain in the residual and are closed by other pieces.

\subsection{The annulus}\label{sec:annulus}
\begin{lemma}[Slab lemma]\label{lem:slab}
With the half-widths $r=(r_0,\dots,r_4)$ of $\Bzp$ (Section~\ref{sec:boxes}) put, for $s\in\{-1,1\}$,
\[
 \mathcal H_s=s\,[1/100,r_0]\times\prod_{k=1}^4[-r_k,r_k].
\]
For each $s=\pm1$ and every $h\in\mathcal H_s$,
\[
 W(A(\xpin+h))\ge\tfrac{21}{20}\epsb,\qquad\text{and}\qquad \xpin+\mathcal H_s=\bigcup_{t\in\{-1,0,1\}^5,\ t_0=s}B_t .
\]
All boxes are closed. Hence $\mathrm{Slack}$ holds on both slabs (Corollary~\ref{lem:closedw}).
\end{lemma}

\begin{proof}
The union identity is exact: for each sign the $81$ boxes $B_t$ with $t_0=s$ are the products of the canonical three-interval partitions of the other four axes, and they lie in the slab with exactly matching total volume. The inequality is certified on a closed exact dyadic tiling of the two slabs by $14$ leaves ($8$ for $s=-1$, $6$ for $s=+1$), each by an order-$6$ Taylor model of $W\circ A$ followed by an exact polynomial sub-box search, with the same semantics as the Score exclusion leaves.
\end{proof}

\begin{lemma}[Annular exclusion]\label{lem:annulus}
$\mathrm{Slack}$ holds on $\Bzp\setminus\interior(\Bone)=\bigcup_{s\ne0}B_s$ (a closed set containing $\partial\Bone$).
\end{lemma}

\begin{proof}
The $162$ boxes $B_s$ with $s_0\ne0$ (nonzero $\alpha$-offset) make up the two slabs of Lemma~\ref{lem:slab}, on which $\mathrm{Slack}$ holds. The $80$ boxes with $s_0=0$ fall into $26$ orbits under the box group $H=\langle s_1,s_2\rangle=\{I,P_1,P_2,P_1P_2\}$, where $P_1=s_1:(p_x,q_x)\mapsto(-p_x,-q_x)$ and $P_2=s_2:(p_x,p_n)\leftrightarrow(q_x,q_n)$ (with the label swap $(a,a')\leftrightarrow(b,b')$). Each $P_g$ fixes $\xpin$, maps each $B_s$ exactly onto some $B_{s'}$ (the tiling is $H$-invariant because $r_1=r_3$ and $r_2=r_4$; it is not invariant under all of $G$, since for example $s_3$ moves the centre of $\Bzp$), and has an orthogonal partner preserving separation and the $155$-term $S_A$; hence the proved $\mathrm{Slack}$ statement (not the certificate) transfers from a box to its image. Each orbit representative is excluded by Corollary~\ref{lem:joint}: $24$ orbits without auxiliary cones, with minimum all-in-cone sums ranging from $\approx1.0849\,\epsb$ to $\approx9.37\,\epsb$, and $2$ orbits with auxiliary cones, with minima $6791/5000\cdot\epsb=1.3582\,\epsb$ and $2239/1000\cdot\epsb$.
\end{proof}

Since $\Bone$ is closed, the annulus and $\Bone$ overlap exactly on $\partial\Bone$; a frame there is excluded by $\mathrm{Slack}$.

\subsection{Completeness of the cover}
Rational endpoints of all pieces generate cuts that divide each remaining leaf into closed elementary cells. Each elementary cell must lie in a certified piece or pass strict rational disk exclusion (inadmissible). Containment and disk exclusion are decided by exact rational comparisons. With the $176$ far cells, the $778$ near pieces and the $4$ inner image boxes ($958$ pieces), every elementary cell is covered: $16{,}815$ cells by $\mathrm{Slack}$ pieces, $3{,}147$ by transported exclusion and $2{,}016$ by transported recognition. The residual is empty. This establishes the finite cover used in Section~\ref{sec:coverproof}.

\subsection{Proof of the frame-cover theorem and of Proposition (B)}\label{sec:coverproof}

\begin{proof}[Proof of Theorem~\ref{prop:cover}]
First, $\mathrm{Rec}$ holds on all of $\Bzp\cap\Omega$: on $\Bzp\setminus\interior(\Bone)$ $\mathrm{Slack}$ holds (Lemma~\ref{lem:annulus}), so $\mathrm{Rec}$ holds vacuously, and on $\Bone$ it holds by Lemma~\ref{lem:b1}; the two closed sets overlap on $\partial\Bone$, where both arguments apply. Now let $x\in\FD$ be admissible. By the verified finite cover, $x$ lies in a piece of kind (1), (2) or (3) (kind (4) contains no admissible point). In case (1), $\mathrm{Slack}$ and hence $\mathrm{Rec}$ hold at $x$. In cases (2) and (3), $\mathrm{Rec}$ holds on $C$, respectively on $\Bzp\cap\Omega$, and Corollary~\ref{cor:transport} pulls it back to $x$.
\end{proof}

\begin{proof}[Proof of Proposition~\ref{prop:B}]
Let $X$ have distinct points, $E(X)\le\Ucap$ and $k(X)=2$. By Lemma~\ref{lem:sep}, $X$ is separated. By Lemma~\ref{lem:domain}, there are $Q\in\OO$, a pair-compatible labelling and an admissible $x\in\FD$ such that the frame of $QX$ is $A(x)$; let $Y$ be the other seven points of $QX$. Then $A(x)\cup Y$ is separated and, by Lemma~\ref{lem:nslack}, $S_{A(x)}(Y)\le E(X)-\Lrig\le\Ucap-\Lrig\le\epsb$. By Theorem~\ref{prop:cover}, $\mathrm{Rec}(x)$ holds, so $d(QX,\Pstar)^2<38685/10^6$, and $d(X,\Pstar)=d(QX,\Pstar)$ by $\OO$-invariance of $d$.
\end{proof}

\section{Proposition (C): the local theorem}\label{sec:local}

This section proves Proposition~\ref{prop:C}, a quantitative local rigidity estimate around $\Pstar$ that needs no separation or energy hypothesis. The inner ball $d\le1/10$ is treated by a Legendre expansion of the energy, a degree-$4$ Putinar certificate at the outer radius and concavity in the radius; the shell $1/10\le d\le1/5$ is treated by a degree-$6$ Taylor bound and a $C_{2v}$-blocked degree-$6$ Putinar certificate.

\begin{theorem}[Local rigidity]\label{thm:local}
For every $X\in(\Sph)^{11}$, with $d=d(X,\Pstar)$:
\begin{enumerate}
\item[(i)] if $d\le 1/10$ then $E(X)-\Estar\ge d^2/500$;
\item[(ii)] if $1/10\le d\le 1/5$ then $E(X)-\Estar\ge d^2/50$.
\end{enumerate}
Here $\Pstar=P(\theta^*)$ is the certified stationary root. Part (ii) also holds for every $\theta\in\Theta^*$, with $d(X,P(\theta))$ and $E(P(\theta))$ in place of $d$ and $\Estar$; part (i) is proved for $P(\theta^*)$, using interval enclosures of $P(\theta^*)$ obtained from $\Theta^*$.
\end{theorem}

\begin{corollary}\label{cor:local}
If $d(X,\Pstar)\le1/5$ then $E(X)-\Estar\ge d(X,\Pstar)^2/500$.
\end{corollary}

View configurations as $11\times3$ matrices with points as rows, and let $\|\cdot\|_F$ be the square root of the sum of squared entries. For a fixed labelling put $\rho(X):=\min_{Q\in\OO}\|XQ-\Pstar\|_F$ (the labelled Procrustes distance), so that $d(X,\Pstar)=\min_\sigma\rho(X_\sigma)$. It suffices to prove both bounds with $\rho$ in place of $d$ and then minimize over the finitely many relabellings.

\begin{proof}[Proof of (i)]
\emph{Set-up.} Let $\lambda_i$ be the Lagrange multipliers of $\Pstar$ ($\nabla_iE=\lambda_ip^*_i$), let the columns of $R$ span the infinitesimal rotations at $\Pstar$, and put $A:=\operatorname{Hess}E(\Pstar)-\operatorname{diag}(\lambda_iI_3)+RR^{\mathsf T}$ and $T:=D^3E(\Pstar)$, using ambient derivatives. Let $B$ ($33\times30$) be an orthonormal basis of $R^\perp$.

\emph{Alignment.} If $\rho=0$, the desired bound is immediate. Assume $\rho>0$. For an optimal $Q$, the displacement $\eta:=XQ-\Pstar$ satisfies the first-order Procrustes condition $R^{\mathsf T}\eta=0$, so $\eta=\rho Bz$ with $|z|=1$ and $\rho=\rho(X)$.

\emph{Legendre series.} For each pair put $\ell_{ij}=|p^*_i-p^*_j|$ and $w_{ij}=\eta_i-\eta_j$; then $|w_{ij}|\le\sqrt2\rho<\ell_{ij}$ for $\rho\le\rho_0:=1/10$. The candidate enclosure certifies $\ell_{ij}>97/100$. The sphere identities give $p_i^*\cdot\eta_i=-|\eta_i|^2/2$, so stationarity converts the linear energy term into $-\tfrac12\sum_i\lambda_i|\eta_i|^2$. The rotational term vanishes by alignment. Expanding $1/|p^*_i-p^*_j+w_{ij}|$ in Legendre polynomials and bounding the tail therefore gives
\[
 E(X)-\Estar\ge\rho^2F_\rho(z),\qquad
 F_\rho(z)=\tfrac12q(z)+\tfrac\rho6T(Bz)-\rho^2Q_4(z),
\]
with $q(z)=z^{\mathsf T}B^{\mathsf T}ABz$, $Q_4(z)=\sum_{i<j}b'_{ij}|(Bz)_i-(Bz)_j|^4$ and $b'_{ij}=1/(\ell_{ij}^4(\ell_{ij}-\sqrt2\rho_0))$.

\emph{Two endpoints, then concavity.} For fixed $z$, $F_\rho(z)$ is a quadratic polynomial in $\rho$ with leading coefficient $-Q_4(z)\le0$, hence concave in $\rho$. Both endpoint bounds are verified, with $c=1/500$:
\begin{itemize}
\item $\rho=0$: $F_0=q/2\ge c$ on $|z|=1$, i.e.\ $B^{\mathsf T}AB-2cI\succ0$ (interval Cholesky);
\item $\rho=\rho_0$: $F_{\rho_0}(z)-c=v(z)^{\mathsf T}Gv(z)+\ell(z)(1-|z|^2)$ with $G\succeq0$, a degree-$4$ Putinar certificate~\cite{Putinar1993} with a $496\times496$ Gram matrix on the basis $(1,z_a,z_az_b)$, verified by interval Cholesky after the ball residual of the identity is redistributed exactly into $G$.
\end{itemize}
By concavity, $F_\rho(z)\ge\min(F_0(z),F_{\rho_0}(z))\ge c$ for all $\rho\in[0,\rho_0]$, hence $E-\Estar\ge\rho^2/500$ for $\rho\le1/10$. (Concavity alone would not make the single endpoint $\rho_0$ sufficient.)
\end{proof}

\begin{proof}[Proof of (ii)]
\emph{Chart.} Fix $\theta\in\Theta^*$, write $P=P(\theta)$, and let $R$ and $\rho$ denote the matrix of infinitesimal rotations and labelled distance for this $P$. Let $H=\{u=(u_i):p_i\cdot u_i=0,\ R^{\mathsf T}u=0\}$ ($\dim H=19$) with an exact orthonormal basis $B=B(\theta)$ constructed for each $\theta\in\Theta^*$. For $q\in\R^{19}$ put $u=Bq$, $t_i=|u_i|^2$ and $X_i(q)=\sqrt{1-t_i}\,p_i+u_i$. Then $|X_i-p_i|^2=2-2\sqrt{1-t_i}$, and
\[
 D(q):=\sum_i\bigl(2-2\sqrt{1-t_i}\bigr)
\]
is the squared distance to $P$ in this chart. For an aligned configuration, the tangential parts $u_i=X_i-(p_i\cdot X_i)p_i$ satisfy $R^{\mathsf T}u=0$. The condition $|X_i-p_i|\le1/5$ gives $p_i\cdot X_i>0$, selecting the positive square root. Every $X$ with $1/10\le\rho(X)\le1/5$ is, after optimal alignment, of the form $X(q)$ with $D(q)=\rho(X)^2$ and
\[
 |q|^2=D(q)-\frac14\sum_i|X_i-p_i|^4,
 \qquad \frac{399}{40000}\le|q|^2\le\frac1{25}.
\]
Indeed, $\sum_i|X_i-p_i|^4\le D(q)^2$ and $1/100\le D(q)\le1/25$.

\emph{Penalized function.} With $c=1/50$ define
\[
 G(q):=E(X(q))-E(P)-c\,D(q).
\]
The claim (ii) is exactly $G\ge0$ on the shell.

\emph{Taylor bound.} Put $r_s=1/5$ and choose rational lower bounds $\ell_{ij}$ with $97/100\le\ell_{ij}<|p_i-p_j|$ (in this proof $\ell_{ij}$ denotes these rationals). Define
\[
 M_\ell(s)=\frac1{\ell-(99/70)s-(1-\sqrt{1-s^2})}
          =\sum_{n\ge0}\beta_n(\ell)s^n .
\]
The denominator is positive for $0\le s\le r_s$, and all coefficients $\beta_n$ are nonnegative. The bound $99/70>\sqrt2$ controls the tangential displacement of a pair, while $1-\sqrt{1-s^2}$ controls its radial displacement. Thus $M_\ell$ majorizes the absolute pair-energy series. Choose rational constants satisfying
\begin{align*}
 \alpha_{ij}&\ge
 \frac{M_{\ell_{ij}}(r_s)-\sum_{n=0}^6\beta_n(\ell_{ij})r_s^n}{r_s^6},\\
 \gamma_D&\ge\frac{2c}{r_s^6}
 \left(1-\sqrt{1-r_s^2}-\frac{r_s^2}{2}
                  -\frac{r_s^4}{8}-\frac{r_s^6}{16}\right),
\end{align*}
and set
\[
 R_6(q)=\sum_{i<j}\alpha_{ij}(t_i+t_j)^3+\gamma_D\sum_i t_i^3.
\]
For $s\le r_s$, every tail term of degree $n\ge7$ is bounded by $s^6r_s^{n-6}$. Applying this with $s^2=t_i+t_j$ bounds the energy remainder; the same argument bounds the remainder in the penalty $cD$. If $T_6$ is the degree-six Taylor polynomial of $G$, then
\[
 G(q)\ge P_6(q):=T_6(q)-R_6(q)\qquad(|q|\le r_s).
\]

\emph{Certificate.} Set $x=q/r_s$ and $p(x)=P_6(r_sx)/r_s^2$. A rational polynomial $\hat p$ approximates $p$ with coefficient-$\ell^1$ error at most $\varepsilon=10^{-6}$. With $m=1/1000$, the exact certificate is
\[
\begin{aligned}
 \hat p-\varepsilon-m=\sum_\chi\bigl(&
 v_{3,\chi}^{\mathsf T}Q_{0,\chi}v_{3,\chi}
 +g_-v_{2,\chi}^{\mathsf T}Q_{-,\chi}v_{2,\chi}\\
 &+g_+v_{2,\chi}^{\mathsf T}Q_{+,\chi}v_{2,\chi}
 +g_-g_+v_{1,\chi}^{\mathsf T}Q_{\times,\chi}v_{1,\chi}\bigr),
\end{aligned}
\]
where
\[
 g_-=|x|^2-\frac{399}{1600},\qquad g_+=1-|x|^2.
\]
The sum runs over the four characters of $C_{2v}$, and $v_{d,\chi}$ lists the monomials of degree at most $d$ transforming by character $\chi$. All sixteen Gram blocks are positive semidefinite. Their positivity and the polynomial identity are verified by the methods of Appendix~\ref{sec:verification}. On the shell, $g_-,g_+\ge0$ and $|x^\alpha|\le1$, so $p\ge\hat p-\varepsilon\ge m$. It follows that
\[
 G(q)\ge r_s^2m=\frac1{25000}>0,
\]
which proves (ii).
\end{proof}

\begin{proof}[Proof of Corollary~\ref{cor:local}]
Minimize over relabellings; on $[1/10,1/5]$ use $d^2/50\ge d^2/500$.
\end{proof}

\section*{Data availability}\label{sec:data}
The verification code, exact certificates and Lean~4 formalization of the deduction from the certificate facts are archived at Zenodo, \url{https://doi.org/10.5281/zenodo.24915372}, Version~1.1.0. The archive also contains the verification results and instructions for reproducing them.

\subsection*{Use of AI tools}
Claude (Anthropic) and Codex (OpenAI) were used to assist with editing the paper and with checking the mathematical proofs and the verification code.

\appendix

\section{Constants}\label{app:constants}

\begin{longtable}{@{}p{0.22\textwidth}p{0.72\textwidth}@{}}
\toprule
symbol & value\\
\midrule
\endhead
$\Estar$ & $40.596450508190605386635531358334473018353364067819\pm2.04\cdot10^{-49}$ (rounded enclosure; the full rational enclosure has width approximately $2.65\cdot10^{-122}$)\\
$\Ucap$ & $4059645051/10^8$\\
$\Lrig$ & $N_L/D_L\approx40.5964500762248812$ (exact numerator and denominator below)\\
$\epsb$ & $4337752/10^{13}$\\
$\epsb-(\Ucap-\Lrig)$ & $\approx8.1160\cdot10^{-14}$ (exact value below)\\
$\Tthr$ & $\frac{21}{20}\epsb=11386599/(25\cdot10^{12})$\\
$\lambda$ (global bound) & $\min_{[-1,73/100]}(f-p)\ge0.7381172741131796$\\
$\|s\|_1$ (global bound) & $\approx1.4\cdot10^{-17}$\\
separation cap & $73/100$\\
marked-pair cut $c_1$ & $-99/100$\\
second count cut $c_2$ & $-971/1000$\\
$\mathrm{RP}$ & $177/2500$\\
$\FD$ & $[231/625,3003/2500]\times[0,\mathrm{RP}]^2\times[-\mathrm{RP},\mathrm{RP}]^2$\\
$\alpha$-range & $[\frac12\arccos(147/199),\frac\pi2-\frac12\arccos(147/199)]\approx[0.369833,1.200963]$\\
$\xpin$ & $(138445577629/2^{37},0,24304014257/2^{40},0,24304014257/2^{40})$\\
$\Bone$ & $\xpin+[-1/100,1/100]^5$\\
$\Bzp$ & $\xpin+\prod_k[-r_k,r_k]$,\newline $r=(303/10000,\,3/100,\,303/10000,\,3/100,\,303/10000)$\\
$\kappa$ & $\sqrt{22/25}$ (so $2\kappa^2-1=19/25>73/100$); cone axes $m_g\ne0$\\
auxiliary axes & $(\pm29/50,0,81/100)$\\
tube & $\Lambda=1000$, shift $-3/2$, $\mathrm{cap}_0=16/100$, $\mathrm{cap}_{j\ge1}=6/100$, $Z_j=2\,\mathrm{cap}_j$; $(1+\beta+32/5)/\Lambda<38685/10^6<1/25$\\
local & $(1/10,1/500)$ inner; $(1/5,1/50)$ shell\\
\bottomrule
\end{longtable}

\subsection{Exact energy constants}\label{app:energyconstants}
The following rational constants define the lower bound and the slack budget.
\begin{itemize}
\item The \emph{energy cap} $\Ucap=4059645051/10^8=40.59645051$. One has $\Estar<\Ucap$ and $\Ucap-\Estar\approx1.81\cdot10^{-9}$.
\item The \emph{unrestricted lower bound} $\Lrig=N_L/D_L\approx 40.5964500762248812$, where
{\footnotesize
\begin{align*}
 N_L&=23503738849722416515159621041835735975068009298459244261142501299261543123755923,\\
 D_L&=578960446186580977117854925043439539266349923328202820197287920039565648199680.
\end{align*}}
\item The \emph{slack budget} $\epsb=4337752/10^{13}$. Exactly, $\Ucap-\Lrig\le\epsb$; the margin $\epsb-(\Ucap-\Lrig)=N_M/D_M\approx 8.1160\cdot10^{-14}>0$, where
{\footnotesize
\begin{align*}
 N_M&=11471718892042344464550968610293186610167342948678905538578483432676540291,\\
 D_M&=141347765182270746366663800059433481266198711750049516649728496103409582080000000000000.
\end{align*}}
\item The \emph{slack threshold} $\Tthr=\tfrac{21}{20}\epsb=11386599/(25\cdot10^{12})$. Note $\Tthr>\epsb$.
\end{itemize}

\subsection{Count-certificate margins}\label{app:countmargins}
The exact margins are $N/D$ with
{\footnotesize
\begin{align*}
 C_1:&\ \tfrac{5902677966850285662253273288446202750748972170959366975729519}{39231885846166754773973683895047915100639721527900215705600000000},\\
 C_2:&\ \tfrac{46990484762773186417154439095805627498932718532515771744094179}{627710173538668076383578942320766641610235544446403451289600000000},\\
 C_3:&\ \tfrac{153092522892982872954490617319794288748389831557044866149508027}{313855086769334038191789471160383320805117772223201725644800000000}.
\end{align*}}

\section{The isolating box for the candidate}\label{app:box}

The box $\Theta^*=\prod_{\theta\in\{a,b,c,d,e\}}[\theta^-,\theta^+]$ of Definition~\ref{def:candidate} has the following exact endpoints. Each endpoint is $\theta^\pm=N^\pm/2^{e_\theta}$ with the integer numerators below (line breaks inside a numerator carry no meaning). The parameters refer to the family $P(\theta)$ of Section~\ref{sec:candidate}.

{\scriptsize\raggedright
\noindent$\boldsymbol{a}$: $e_a=446$, width $\approx3.718\cdot10^{-62}$.\\
$N^-=$\texttt{18705\allowbreak 7456468476\allowbreak 7998424919\allowbreak 3029729555\allowbreak 3684574505\allowbreak 6352643288\allowbreak 6387229246\allowbreak 3576621256\allowbreak 6681220911\allowbreak 2719324365\allowbreak 4992743942\allowbreak 4189064249\allowbreak 3355324054\allowbreak 3218466005}\\
$N^+=$\texttt{18705\allowbreak 7456468476\allowbreak 7998424919\allowbreak 3029729555\allowbreak 3684574505\allowbreak 6352643288\allowbreak 6387229921\allowbreak 9428848064\allowbreak 9253823268\allowbreak 8906066417\allowbreak 6820958150\allowbreak 8679013992\allowbreak 7881238319\allowbreak 0065708245}\par\medskip
\noindent$\boldsymbol{b}$: $e_b=442$, width $\approx3.532\cdot10^{-62}$.\\
$N^-=$\texttt{1591\allowbreak 8119532420\allowbreak 8776919918\allowbreak 4476748610\allowbreak 3611701574\allowbreak 8877340699\allowbreak 9488456370\allowbreak 2085205349\allowbreak 5899185708\allowbreak 3433049118\allowbreak 7482187834\allowbreak 9948611776\allowbreak 9359310194\allowbreak 9021335509}\\
$N^+=$\texttt{1591\allowbreak 8119532420\allowbreak 8776919918\allowbreak 4476748610\allowbreak 3611701574\allowbreak 8877340699\allowbreak 9488456410\allowbreak 3225295582\allowbreak 1791929765\allowbreak 6132412519\allowbreak 8002439978\allowbreak 6585398263\allowbreak 2725379479\allowbreak 5008962517}\par\medskip
\noindent$\boldsymbol{c}$: $e_c=447$, width $\approx5.335\cdot10^{-63}$.\\
$N^-=$\texttt{18861\allowbreak 0655524008\allowbreak 2561436816\allowbreak 6924221241\allowbreak 4555834463\allowbreak 6258150727\allowbreak 6786092101\allowbreak 1128865647\allowbreak 5070556859\allowbreak 1023927622\allowbreak 8899125073\allowbreak 8861045141\allowbreak 8627423174\allowbreak 1740527999}\\
$N^+=$\texttt{18861\allowbreak 0655524008\allowbreak 2561436816\allowbreak 6924221241\allowbreak 4555834463\allowbreak 6258150727\allowbreak 6786092295\allowbreak 0000833910\allowbreak 9326258230\allowbreak 5102961145\allowbreak 6751173036\allowbreak 6699063366\allowbreak 2842150121\allowbreak 9541660031}\par\medskip
\noindent$\boldsymbol{d}$: $e_d=448$, width $\approx5.158\cdot10^{-62}$.\\
$N^-=$\texttt{156733\allowbreak 6615357498\allowbreak 2600673285\allowbreak 3778704921\allowbreak 1925021392\allowbreak 0212886945\allowbreak 3218859475\allowbreak 8432285120\allowbreak 3307502031\allowbreak 0502512575\allowbreak 1730036874\allowbreak 8819360527\allowbreak 8054086580\allowbreak 7656768423}\\
$N^+=$\texttt{156733\allowbreak 6615357498\allowbreak 2600673285\allowbreak 3778704921\allowbreak 1925021392\allowbreak 0212886945\allowbreak 3218863224\allowbreak 9664882451\allowbreak 8985669855\allowbreak 5305832934\allowbreak 7133926548\allowbreak 7289879572\allowbreak 8304653988\allowbreak 4089660327}\par\medskip
\noindent$\boldsymbol{e}$: $e_e=448$, width $\approx3.171\cdot10^{-62}$.\\
$N^-=$\texttt{182297\allowbreak 1915085568\allowbreak 7451382890\allowbreak 9199318157\allowbreak 5236693151\allowbreak 6133184188\allowbreak 8673348467\allowbreak 5916825196\allowbreak 2004558099\allowbreak 3725244172\allowbreak 3074106281\allowbreak 2565083313\allowbreak 5102542259\allowbreak 0582455559}\\
$N^+=$\texttt{182297\allowbreak 1915085568\allowbreak 7451382890\allowbreak 9199318157\allowbreak 5236693151\allowbreak 6133184188\allowbreak 8673350772\allowbreak 5858267374\allowbreak 4620530475\allowbreak 2057362880\allowbreak 3206163754\allowbreak 0270915762\allowbreak 8350468170\allowbreak 0071046407}\par\medskip
}

\section{The semidefinite blocks and their positivity}\label{app:sdp}

This appendix gives the twelve original blocks $M_b(y)$ of Section~\ref{sec:global} and the reason each is positive semidefinite at $y=y(X)$ for every real separated configuration $X$. Let $N=11$, and let $L_2,L_3,L_4$ denote averages over ordered pairs, triples and quadruples of \emph{distinct} indices. For a root $a$ and indices $x,y$ write $u=t_{ax}$, $v=t_{ay}$, $t=t_{xy}$. Sums $\sum_{x,y}$ below run over \emph{all} indices, coincidences included; expanding such a sum into distinct-index averages produces the stated coincidence weights, and every resulting average is a coordinate of $y$. No formula divides by a Gram determinant, so degenerate triples, coplanar quadruples and antipodal roots are covered.

\begin{enumerate}
\item \emph{Ordinary blocks} ($\mathrm{ORD}$, three blocks). Entries $L_4\bigl(w\cdot z^{B_i+B_j}\bigr)$ over a monomial basis $B$ in the six Gram entries $z$ of a quadruple, with weight $w=1$ (degree $\le9$), $w=\Delta_{012}=1+2t_{01}t_{02}t_{12}-t_{01}^2-t_{02}^2-t_{12}^2$, or $w=(t_{01}+1)(73/100-t_{01})$. Each is an average of $w\,VV^{\mathsf T}$ with $w\ge0$: $\Delta_{012}$ is the Gram determinant of three unit vectors, and the box weight is nonnegative for $t_{01}\in[-1,73/100]$.
\item \emph{Three-point blocks} (four blocks, $k=0,1,2,3$). Entries
\[
 M_{ij}=\frac1{N(N-1)}\sum_a\sum_{x,y}u^iv^jQ_k(u,v,t),
\]
with $Q_0=1$, $Q_1=\zeta_1$, $Q_k=2\zeta_1Q_{k-1}-\zeta_2Q_{k-2}$, where $\zeta_1=t-uv$ and $\zeta_2=(1-u^2)(1-v^2)$. If $\xi_x\in\mathbb C$ is the complex coordinate of the orthogonal projection of $x$ to $a^\perp$ (in a fixed orthonormal basis of $a^\perp$), then $\zeta=\xi_x\bar\xi_y$ satisfies $\zeta+\bar\zeta=2\zeta_1$ and $\zeta\bar\zeta=\zeta_2$, so $Q_k=\operatorname{Re}(\zeta^k)=\operatorname{Re}(\xi_x^k\bar\xi_y^k)$. Hence the contribution of the root $a$ is $\operatorname{Re}(WW^{\mathsf H})$ with $W_i=\sum_xu_x^i\xi_x^k$, which is real positive semidefinite. Expanding the double sum gives weight $N-2=9$ for $x,y,a$ distinct (an $L_3$ term), weights $1,1,1$ for the coincidences $x=a$, $y=a$, $x=y$ (each an $L_2$ term), and weight $1/(N-1)=1/10$ for $x=y=a$; for the constant entry the weights sum to $9+1+1+1+1/10=121/10=N^2/(N-1)$, as required.
\item \emph{Symmetric three-point block} (one block). Entries $L_3(s_is_j)$ with $s_e=u^{e_0}v^{e_1}t^{e_2}+[e_1\ne e_2]\,u^{e_0}v^{e_2}t^{e_1}$; an average of outer products of real vectors.
\item \emph{Two-rooted kernels} (two blocks). Entries
\[
 M_{ij}=\frac1{N(N-1)}\sum_{a\ne b}\Bigl(\sum_x\psi_i(a,b,x)\Bigr)\Bigl(\sum_y\psi_j(a,b,y)\Bigr),
\]
with $\psi=\varphi_e:=t_{ab}^{e_0}t_{ax}^{e_1}t_{bx}^{e_2}$ or $\psi=\det(a,b,x)\,\varphi_e$. Each root pair contributes an outer product $v_{ab}v_{ab}^{\mathsf T}$, so $M$ is positive semidefinite. By the Cauchy--Binet formula, $\det(a,b,x)\det(a,b,y)$ is the determinant of the $3\times3$ matrix of inner products between $(a,b,x)$ and $(a,b,y)$, a polynomial in Gram entries. The coincidence patterns $x\in\{a,b,\text{new}\}$, $y\in\{a,b,x,\text{new}\}$ receive weight $1$ (two labels), $N-2=9$ (three labels) or $(N-2)(N-3)=72$ (four labels), with total $4+45+72=121=N^2$. Positivity comes from the \emph{whole rooted square}: an individual mixed term $\det(a,b,x)\det(a,b,y)$ with $x\ne y$ need not be nonnegative, and no termwise claim is made.
\item \emph{Localized kernels} (two blocks). As in (4), with each $v_{ab}v_{ab}^{\mathsf T}$ multiplied by $(t_{ab}+1)(73/100-t_{ab})\ge0$. This weight depends only on the distinct roots $a\ne b$, so it multiplies an entire rooted square.
\item \emph{Equality rows} ($1{,}985$). $L_4(\det G_4\cdot z^g)=0$, because $\det G_4=0$ for any four vectors in $\R^3$; multipliers of either sign are allowed.
\item \emph{Compressions.} Replacing $M_b$ by $U_j^{\mathsf T}M_bU_j$ is valid for any real $U_j$; no symmetry argument is needed.
\end{enumerate}
In total there are $3+4+1+2+2=12$ original blocks.

\subsection{The additional blocks for the count certificates}
The three count certificates in Lemma~\ref{lem:threecert} use twenty-nine block families. In addition to the twelve above, they use the six three-point blocks with $k=4,\ldots,9$; the recurrence and complex-square argument apply unchanged.

The remaining eleven families are weighted three-point sum-of-squares blocks
\[
 M_{ij}=L_3(w\,s_i s_j),\qquad
 w\in\{1,u+1,h-u,(u+1)(h-u),\Delta,\Delta(u+1)(h-u)\},
\]
where $h=73/100$ and $\Delta=1+2uvt-u^2-v^2-t^2$. For each weight there is a symmetric and an antisymmetric monomial basis under interchange of $v$ and $t$. The symmetric basis is the one above, indexed by $e_1\le e_2$; the antisymmetric basis consists of
\[
 u^{e_0}v^{e_1}t^{e_2}-u^{e_0}v^{e_2}t^{e_1},
 \qquad e_1<e_2,\qquad
 |e|\le\left\lfloor\frac{18-\deg w}{2}\right\rfloor .
\]
The same degree bound applies to the symmetric basis. The unweighted symmetric family is already among the twelve original blocks, leaving eleven additional families. Every weight is nonnegative on separated triples, so
\[
 c^{\mathsf T}Mc=L_3\!\left(w\left(\sum_i c_i s_i\right)^2\right)\ge0.
\]
These arguments are independent of the pair counts used to select the scalar bins.

\section{Certificate statistics}\label{app:stats}

\begin{longtable}{@{}p{0.25\textwidth}p{0.69\textwidth}@{}}
\toprule
component & statistics\\
\midrule
\endhead
Candidate & Arb $450$ bits; Krawczyk box radius $\approx10^{-6}$; $\Theta^*$ widths $<5.2\cdot10^{-62}$\\
Count certificates & $3$ ($C_1,C_2,C_3$)\\
Local inner ball & degree-$4$ Putinar certificate, $496\times496$ Gram matrix\\
Local shell & $16$ Gram blocks; $177{,}100$ monomials ($44{,}506$ + $132{,}594$); two $49\times49$ blocks, min pivot $>9.14\cdot10^{-4}$; coefficient error $\le4.73\cdot10^{-42}$\\
Global bound & degree $9$; $12$ blocks in $23$ pieces; $p$ of degree $18$\\
$W$ & degree $18$; $134{,}596$ monomials; denominator $144\cdot100\cdot2^{200}$\\
$S_A$ & $155$ terms ($1+28+126$)\\
Scan tree & $84$ roots; $31{,}984$ nodes; $16{,}034$ leaves ($1{,}244$ inadmissible, $12{,}091$ score exclusions, $2{,}699$ remaining)\\
Far cells & $176$ cells; $504{,}580$ separation or unary bounds\\
Near residual & $778$ pieces ($146$ + $148$ + $484$); $47$ certified unary cells\\
Inner image boxes & $4$\\
Annulus & $242$ boxes: $162$ with nonzero $\alpha$-offset in $2$ slabs ($14$ leaves); $80$ with zero $\alpha$-offset in $26$ orbits ($24$ without and $2$ with auxiliary cones)\\
Exact cover & $958$ pieces; cells $16{,}815$ $\mathrm{Slack}$, $3{,}147$ Transported exclusion, $2{,}016$ Transported recognition; residual $0$\\
Chart assignment & $6{,}732$ root patches, $4$ of them refined over the $32$ half-cells of $\Bone$ ($6{,}856$ sphere leaves); $5{,}056$ chart-annulus leaves ($1{,}984+1{,}536+1{,}536$); $11{,}912$ leaves in all\\
Distance bound & $177$ branch-and-bound leaves ($2+40+66+69$); $20\times20$ exact $LDL^{\mathsf T}$\\
Independent sample & $850/850$ agree; $10/10$ planted false claims refuted\\
\bottomrule
\end{longtable}

\section{Verification methods}\label{sec:verification}

The finite certificates and their verification results are archived at \url{https://doi.org/10.5281/zenodo.24915372}, Version~1.1.0. The computations establish inequalities on continuous domains by the following methods.

\emph{Exact algebra.} Polynomial identities, matrix entries, count bounds and box endpoints are rational. Positive definiteness is verified by exact elimination: positive leading principal minors, or an $LDL^{\mathsf T}$ factorization with positive diagonal pivots. The score identity~\eqref{eq:W} is checked coefficient by coefficient, including its $\Sym_4$ invariance and normalization. Scalar lower bounds use rigorous interval subdivision or exact polynomial root isolation, with endpoint ownership as specified in Section~\ref{sec:ksplit}.

\emph{Validated analytic bounds.} Arb ball arithmetic~\cite{Johansson2017} encloses each analytic value by a midpoint and a rigorously bounded radius. It verifies the Krawczyk inclusions, trigonometric and square-root bounds, and the Taylor-model remainder estimates. The candidate box is checked directly; its validity depends on its rational endpoints and the Krawczyk inequalities. Interval Cholesky factorizations verify the local positive matrices, with coefficient errors absorbed into the stated margins.

\emph{Coverage.} Every subdivision is checked against its parent region with exact rational endpoints. The sphere patches cover all six gnomonic cube faces; the chart domains and annular regions have complete closed covers. Cone membership follows from corner tests because the cones are convex and a gnomonic patch lies in the positive hull of its corners. Transport uses inverse inclusions, with rigorous comparisons when an endpoint involves $\pi/2$. The final cover leaves no admissible elementary cell uncovered.

\emph{Consistency and independent checks.} The archived verification checks that the coefficients, domains and conclusions used by successive certificates agree. Tests with deliberately altered coefficients, endpoints or covering pieces check that invalid inputs are rejected. A separate implementation reproduced $850$ sampled leaf inequalities and rejected ten planted false claims; this sample supplements the full certificate checks.

\emph{Formal deduction and reproduction.} The accompanying Lean~4 development verifies the implication from the certificate facts to the Main Theorem, including uniqueness and the collision convention. The certificate facts themselves are established by the rational and interval computations described above. The archive supplies the software environment and reproduction instructions.

\end{document}

%% file: figs/proof-flow.tex
\begin{tikzpicture}[
  font=\small,
  every node/.style={align=center},
  box/.style={draw=#1,fill=#1!7,rounded corners=3pt,line width=.6pt,align=center,
              inner xsep=5pt,inner ysep=4pt},
  box/.default=flowGray,
  main/.style={box=okBlue,minimum width=7.1cm},
  side/.style={box=flowGray,minimum width=3.4cm},
  arr/.style={-{Stealth[length=2.2mm]},line width=.6pt,black!75},
  lab/.style={font=\footnotesize,fill=white,inner sep=1.5pt},
  node distance=7mm and 6mm]
\definecolor{okBlue}{HTML}{0072B2}%
\definecolor{okVerm}{HTML}{D55E00}%
\definecolor{okGreen}{HTML}{009E73}%
\colorlet{flowGray}{black!60}%
\node[box=flowGray,minimum width=7.1cm] (X) {A configuration $X=(x_0,\dots,x_{10})\in(\Sph)^{11}$};
\node[main,below=11mm of X] (A)
  {\textbf{(A) Proposition~\ref{prop:A}} \enspace (Section~\ref{sec:ksplit})\\
   $X$ is separated and has exactly $k(X)=2$ marked pairs};
\node[main,below=of A] (B)
  {\textbf{(B) Proposition~\ref{prop:B}} \enspace (Sections~\ref{sec:global}--\ref{sec:cover})\\
   slack budget, frame cover and recognition:\\
   $d(X,\Pstar)^2<38685/10^6<1/25$};
\node[side,left=6mm of B] (col)
  {\textbf{Collision}\\ $x_i=x_j$ for some $i\ne j$:\\ $E(X)=+\infty>\Estar$};
\node[side,right=6mm of B] (high)
  {\textbf{High energy}\\ $E(X)>\Ucap$:\\ $E(X)>\Ucap>\Estar$\\ (Lemma~\ref{lem:pstar})};
\node[main,below=of B] (C)
  {\textbf{(C) Proposition~\ref{prop:C}} \enspace (Section~\ref{sec:local})\\
   local rigidity: since $d(X,\Pstar)<1/5$,\\
   $E(X)-\Estar\ge d(X,\Pstar)^2/500$};
\node[box=okGreen,minimum width=8.4cm,below=9mm of C,line width=.9pt] (M)
  {\textbf{Main Theorem}\enspace $E(X)\ge\Estar$ for every $X$, with equality if and only if\\
   $d(X,\Pstar)=0$, i.e.\ $x_i=Qp^*_{\sigma(i)}$ for some $Q\in\OO$ and $\sigma\in\Sym_{11}$};
\draw[arr] (X.south) -- node[lab,pos=.55] {distinct points, $E(X)\le\Ucap=40.59645051$} (A.north);
\draw[arr] (X.west) -| (col.north);
\draw[arr] (X.east) -| (high.north);
\draw[arr] (A) -- (B);
\draw[arr] (B) -- (C);
\draw[arr] (C) -- (M);
\draw[arr] (col.south) |- (M.west);
\draw[arr] (high.south) |- (M.east);
\end{tikzpicture}

%% file: figs/configuration.tex
\begin{tikzpicture}
\definecolor{okBlue}{HTML}{0072B2}%
\definecolor{okVerm}{HTML}{D55E00}%
\definecolor{okGreen}{HTML}{009E73}%
\definecolor{okPurple}{HTML}{CC79A7}%
\definecolor{okSky}{HTML}{56B4E9}%
\begin{scope}[scale=2.3]
\draw[okGreen,thin,dashed,opacity=.7] (-0.50865,0.86078) -- (-0.52548,0.84952) -- (-0.54168,0.83723) -- (-0.55721,0.82392) -- (-0.57206,0.80961) -- (-0.58622,0.79430) -- (-0.59966,0.77804) -- (-0.61237,0.76082) -- (-0.62434,0.74267) -- (-0.63554,0.72363) -- (-0.64597,0.70369) -- (-0.65562,0.68291) -- (-0.66446,0.66129) -- (-0.67250,0.63886) -- (-0.67971,0.61566) -- (-0.68610,0.59170) -- (-0.69165,0.56703) -- (-0.69636,0.54166) -- (-0.70023,0.51564) -- (-0.70323,0.48898) -- (-0.70538,0.46173) -- (-0.70668,0.43392) -- (-0.70711,0.40558) -- (-0.70668,0.37674) -- (-0.70538,0.34745) -- (-0.70323,0.31773) -- (-0.70023,0.28763) -- (-0.69636,0.25717) -- (-0.69165,0.22641) -- (-0.68610,0.19536) -- (-0.67971,0.16408) -- (-0.67250,0.13260) -- (-0.66446,0.10095) -- (-0.65562,0.06919) -- (-0.64597,0.03734) -- (-0.63554,0.00544) -- (-0.62434,-0.02646) -- (-0.61237,-0.05833) -- (-0.59966,-0.09013) -- (-0.58622,-0.12182) -- (-0.57206,-0.15336) -- (-0.55721,-0.18472) -- (-0.54168,-0.21585) -- (-0.52548,-0.24672) -- (-0.50865,-0.27728) -- (-0.49120,-0.30751) -- (-0.47315,-0.33736) -- (-0.45452,-0.36681) -- (-0.43534,-0.39580) -- (-0.41563,-0.42431) -- (-0.39541,-0.45231) -- (-0.37471,-0.47976) -- (-0.35355,-0.50662) -- (-0.33197,-0.53286) -- (-0.30998,-0.55845) -- (-0.28761,-0.58337) -- (-0.26489,-0.60757) -- (-0.24184,-0.63103) -- (-0.21851,-0.65373) -- (-0.19491,-0.67563) -- (-0.17106,-0.69670) -- (-0.14702,-0.71693) -- (-0.12279,-0.73628) -- (-0.09841,-0.75473) -- (-0.07391,-0.77227) -- (-0.04933,-0.78886) -- (-0.02468,-0.80450) -- (0.00000,-0.81915) -- (0.02468,-0.83281) -- (0.04933,-0.84545) -- (0.07391,-0.85706) -- (0.09841,-0.86763) -- (0.12279,-0.87714) -- (0.14702,-0.88558) -- (0.17106,-0.89294) -- (0.19491,-0.89921) -- (0.21851,-0.90439) -- (0.24184,-0.90847) -- (0.26489,-0.91144) -- (0.28761,-0.91330) -- (0.30998,-0.91404) -- (0.33197,-0.91368) -- (0.35355,-0.91220) -- (0.37471,-0.90960) -- (0.39541,-0.90591) -- (0.41563,-0.90110) -- (0.43534,-0.89520) -- (0.45452,-0.88821) -- (0.47315,-0.88013) -- (0.49120,-0.87099) -- (0.50865,-0.86078);
\draw[okPurple,thin,dashed,opacity=.8] (-0.49120,-0.87099) -- (-0.47315,-0.88013) -- (-0.45452,-0.88821) -- (-0.43534,-0.89520) -- (-0.41563,-0.90110) -- (-0.39541,-0.90591) -- (-0.37471,-0.90960) -- (-0.35355,-0.91220) -- (-0.33197,-0.91368) -- (-0.30998,-0.91404) -- (-0.28761,-0.91330) -- (-0.26489,-0.91144) -- (-0.24184,-0.90847) -- (-0.21851,-0.90439) -- (-0.19491,-0.89921) -- (-0.17106,-0.89294) -- (-0.14702,-0.88558) -- (-0.12279,-0.87714) -- (-0.09841,-0.86763) -- (-0.07391,-0.85706) -- (-0.04933,-0.84545) -- (-0.02468,-0.83281) -- (0.00000,-0.81915) -- (0.02468,-0.80450) -- (0.04933,-0.78886) -- (0.07391,-0.77227) -- (0.09841,-0.75473) -- (0.12279,-0.73628) -- (0.14702,-0.71693) -- (0.17106,-0.69670) -- (0.19491,-0.67563) -- (0.21851,-0.65373) -- (0.24184,-0.63103) -- (0.26489,-0.60757) -- (0.28761,-0.58337) -- (0.30998,-0.55845) -- (0.33197,-0.53286) -- (0.35355,-0.50662) -- (0.37471,-0.47976) -- (0.39541,-0.45231) -- (0.41563,-0.42431) -- (0.43534,-0.39580) -- (0.45452,-0.36681) -- (0.47315,-0.33736) -- (0.49120,-0.30751) -- (0.50865,-0.27728) -- (0.52548,-0.24672) -- (0.54168,-0.21585) -- (0.55721,-0.18472) -- (0.57206,-0.15336) -- (0.58622,-0.12182) -- (0.59966,-0.09013) -- (0.61237,-0.05833) -- (0.62434,-0.02646) -- (0.63554,0.00544) -- (0.64597,0.03734) -- (0.65562,0.06919) -- (0.66446,0.10095) -- (0.67250,0.13260) -- (0.67971,0.16408) -- (0.68610,0.19536) -- (0.69165,0.22641) -- (0.69636,0.25717) -- (0.70023,0.28763) -- (0.70323,0.31773) -- (0.70538,0.34745) -- (0.70668,0.37674) -- (0.70711,0.40558) -- (0.70668,0.43392) -- (0.70538,0.46173) -- (0.70323,0.48898) -- (0.70023,0.51564) -- (0.69636,0.54166) -- (0.69165,0.56703) -- (0.68610,0.59170) -- (0.67971,0.61566) -- (0.67250,0.63886) -- (0.66446,0.66129) -- (0.65562,0.68291) -- (0.64597,0.70369) -- (0.63554,0.72363) -- (0.62434,0.74267) -- (0.61237,0.76082) -- (0.59966,0.77804) -- (0.58622,0.79430) -- (0.57206,0.80961) -- (0.55721,0.82392) -- (0.54168,0.83723) -- (0.52548,0.84952) -- (0.50865,0.86078) -- (0.49120,0.87099);
\draw[black!70,thin] (0.00000,-1.08128) -- (0.00000,1.08128);
\shade[ball color=okSky!22,opacity=.5] (0,0) circle (1);
\draw[black!55,thin] (0,0) circle (1);
\draw[okVerm,densely dashed,line width=.7pt] (0.60599,0.07453) -- (-0.58930,-0.11472);
\draw[okVerm,densely dashed,line width=.7pt] (-0.60599,0.76970) -- (0.58930,-0.79074);
\draw[okGreen,line width=.75pt] (0.70711,-0.40558) -- (0.70668,-0.37674) -- (0.70538,-0.34745) -- (0.70323,-0.31773) -- (0.70023,-0.28763) -- (0.69636,-0.25717) -- (0.69165,-0.22641) -- (0.68610,-0.19536) -- (0.67971,-0.16408) -- (0.67250,-0.13260) -- (0.66446,-0.10095) -- (0.65562,-0.06919) -- (0.64597,-0.03734) -- (0.63554,-0.00544) -- (0.62434,0.02646) -- (0.61237,0.05833) -- (0.59966,0.09013) -- (0.58622,0.12182) -- (0.57206,0.15336) -- (0.55721,0.18472) -- (0.54168,0.21585) -- (0.52548,0.24672) -- (0.50865,0.27728) -- (0.49120,0.30751) -- (0.47315,0.33736) -- (0.45452,0.36681) -- (0.43534,0.39580) -- (0.41563,0.42431) -- (0.39541,0.45231) -- (0.37471,0.47976) -- (0.35355,0.50662) -- (0.33197,0.53286) -- (0.30998,0.55845) -- (0.28761,0.58337) -- (0.26489,0.60757) -- (0.24184,0.63103) -- (0.21851,0.65373) -- (0.19491,0.67563) -- (0.17106,0.69670) -- (0.14702,0.71693) -- (0.12279,0.73628) -- (0.09841,0.75473) -- (0.07391,0.77227) -- (0.04933,0.78886) -- (0.02468,0.80450) -- (0.00000,0.81915) -- (-0.02468,0.83281) -- (-0.04933,0.84545) -- (-0.07391,0.85706) -- (-0.09841,0.86763) -- (-0.12279,0.87714) -- (-0.14702,0.88558) -- (-0.17106,0.89294) -- (-0.19491,0.89921) -- (-0.21851,0.90439) -- (-0.24184,0.90847) -- (-0.26489,0.91144) -- (-0.28761,0.91330) -- (-0.30998,0.91404) -- (-0.33197,0.91368) -- (-0.35355,0.91220) -- (-0.37471,0.90960) -- (-0.39541,0.90591) -- (-0.41563,0.90110) -- (-0.43534,0.89520) -- (-0.45452,0.88821) -- (-0.47315,0.88013) -- (-0.49120,0.87099) -- (-0.50865,0.86078);
\draw[okGreen,line width=.75pt] (0.50865,-0.86078) -- (0.52548,-0.84952) -- (0.54168,-0.83723) -- (0.55721,-0.82392) -- (0.57206,-0.80961) -- (0.58622,-0.79430) -- (0.59966,-0.77804) -- (0.61237,-0.76082) -- (0.62434,-0.74267) -- (0.63554,-0.72363) -- (0.64597,-0.70369) -- (0.65562,-0.68291) -- (0.66446,-0.66129) -- (0.67250,-0.63886) -- (0.67971,-0.61566) -- (0.68610,-0.59170) -- (0.69165,-0.56703) -- (0.69636,-0.54166) -- (0.70023,-0.51564) -- (0.70323,-0.48898) -- (0.70538,-0.46173) -- (0.70668,-0.43392) -- (0.70711,-0.40558);
\draw[okPurple,line width=.75pt] (-0.70711,-0.40558) -- (-0.70668,-0.43392) -- (-0.70538,-0.46173) -- (-0.70323,-0.48898) -- (-0.70023,-0.51564) -- (-0.69636,-0.54166) -- (-0.69165,-0.56703) -- (-0.68610,-0.59170) -- (-0.67971,-0.61566) -- (-0.67250,-0.63886) -- (-0.66446,-0.66129) -- (-0.65562,-0.68291) -- (-0.64597,-0.70369) -- (-0.63554,-0.72363) -- (-0.62434,-0.74267) -- (-0.61237,-0.76082) -- (-0.59966,-0.77804) -- (-0.58622,-0.79430) -- (-0.57206,-0.80961) -- (-0.55721,-0.82392) -- (-0.54168,-0.83723) -- (-0.52548,-0.84952) -- (-0.50865,-0.86078) -- (-0.49120,-0.87099);
\draw[okPurple,line width=.75pt] (0.49120,0.87099) -- (0.47315,0.88013) -- (0.45452,0.88821) -- (0.43534,0.89520) -- (0.41563,0.90110) -- (0.39541,0.90591) -- (0.37471,0.90960) -- (0.35355,0.91220) -- (0.33197,0.91368) -- (0.30998,0.91404) -- (0.28761,0.91330) -- (0.26489,0.91144) -- (0.24184,0.90847) -- (0.21851,0.90439) -- (0.19491,0.89921) -- (0.17106,0.89294) -- (0.14702,0.88558) -- (0.12279,0.87714) -- (0.09841,0.86763) -- (0.07391,0.85706) -- (0.04933,0.84545) -- (0.02468,0.83281) -- (0.00000,0.81915) -- (-0.02468,0.80450) -- (-0.04933,0.78886) -- (-0.07391,0.77227) -- (-0.09841,0.75473) -- (-0.12279,0.73628) -- (-0.14702,0.71693) -- (-0.17106,0.69670) -- (-0.19491,0.67563) -- (-0.21851,0.65373) -- (-0.24184,0.63103) -- (-0.26489,0.60757) -- (-0.28761,0.58337) -- (-0.30998,0.55845) -- (-0.33197,0.53286) -- (-0.35355,0.50662) -- (-0.37471,0.47976) -- (-0.39541,0.45231) -- (-0.41563,0.42431) -- (-0.43534,0.39580) -- (-0.45452,0.36681) -- (-0.47315,0.33736) -- (-0.49120,0.30751) -- (-0.50865,0.27728) -- (-0.52548,0.24672) -- (-0.54168,0.21585) -- (-0.55721,0.18472) -- (-0.57206,0.15336) -- (-0.58622,0.12182) -- (-0.59966,0.09013) -- (-0.61237,0.05833) -- (-0.62434,0.02646) -- (-0.63554,-0.00544) -- (-0.64597,-0.03734) -- (-0.65562,-0.06919) -- (-0.66446,-0.10095) -- (-0.67250,-0.13260) -- (-0.67971,-0.16408) -- (-0.68610,-0.19536) -- (-0.69165,-0.22641) -- (-0.69636,-0.25717) -- (-0.70023,-0.28763) -- (-0.70323,-0.31773) -- (-0.70538,-0.34745) -- (-0.70668,-0.37674) -- (-0.70711,-0.40558);
\draw[black!70,thin,-{Stealth[length=1.6mm]}] (0.00000,0.81915) -- (0.00000,1.08128) node[above,font=\scriptsize,inner sep=1pt] {$z$};
\filldraw[fill=okBlue,draw=white,line width=.5pt] (0.00000,0.81915) circle (0.05);
\node[circle,minimum size=3.2mm,inner sep=0pt,label={[inner sep=0.6pt,font=\scriptsize,text=okBlue!75!black]15:$p_{0}$}] at (0.00000,0.81915) {};
\filldraw[fill=okVerm,draw=white,line width=.5pt] (0.60599,0.07453) circle (0.05);
\node[circle,minimum size=3.2mm,inner sep=0pt,label={[inner sep=0.6pt,font=\scriptsize,text=okVerm!75!black]7:$p_{1}$}] at (0.60599,0.07453) {};
\filldraw[fill=white,draw=okVerm,line width=.7pt] (-0.60599,0.76970) circle (0.04);
\node[circle,minimum size=3.2mm,inner sep=0pt,label={[inner sep=0.6pt,font=\scriptsize,text=okVerm!75!black]128:$p_{2}$}] at (-0.60599,0.76970) {};
\filldraw[fill=white,draw=okBlue,line width=.7pt] (0.25951,0.68336) circle (0.04);
\node[circle,minimum size=3.2mm,inner sep=0pt,label={[inner sep=0.6pt,font=\scriptsize,text=okBlue!75!black]69:$p_{3}$}] at (0.25951,0.68336) {};
\filldraw[fill=okBlue,draw=white,line width=.5pt] (-0.25951,-0.40753) circle (0.05);
\node[circle,minimum size=3.2mm,inner sep=0pt,label={[inner sep=0.6pt,font=\scriptsize,text=okBlue!75!black]-122:$p_{4}$}] at (-0.25951,-0.40753) {};
\filldraw[fill=okBlue,draw=white,line width=.5pt] (-0.95095,-0.01094) circle (0.05);
\node[circle,minimum size=3.2mm,inner sep=0pt,label={[inner sep=0.6pt,font=\scriptsize,text=okBlue!75!black]-179:$p_{5}$}] at (-0.95095,-0.01094) {};
\filldraw[fill=white,draw=okBlue,line width=.7pt] (0.95095,0.28676) circle (0.04);
\node[circle,minimum size=3.2mm,inner sep=0pt,label={[inner sep=0.6pt,font=\scriptsize,text=okBlue!75!black]17:$p_{6}$}] at (0.95095,0.28676) {};
\filldraw[fill=white,draw=okVerm,line width=.7pt] (-0.58930,-0.11472) circle (0.04);
\node[circle,minimum size=3.2mm,inner sep=0pt,label={[inner sep=0.6pt,font=\scriptsize,text=okVerm!75!black]-169:$p_{7}$}] at (-0.58930,-0.11472) {};
\filldraw[fill=okVerm,draw=white,line width=.5pt] (0.58930,-0.79074) circle (0.05);
\node[circle,minimum size=3.2mm,inner sep=0pt,label={[inner sep=0.6pt,font=\scriptsize,text=okVerm!75!black]-53:$p_{8}$}] at (0.58930,-0.79074) {};
\filldraw[fill=white,draw=okBlue,line width=.7pt] (0.41859,-0.42011) circle (0.04);
\node[circle,minimum size=3.2mm,inner sep=0pt,label={[inner sep=0.6pt,font=\scriptsize,text=okBlue!75!black]-45:$p_{9}$}] at (0.41859,-0.42011) {};
\filldraw[fill=white,draw=okBlue,line width=.7pt] (-0.41859,-0.90029) circle (0.04);
\node[circle,minimum size=3.2mm,inner sep=0pt,label={[inner sep=0.6pt,font=\scriptsize,text=okBlue!75!black]-115:$p_{10}$}] at (-0.41859,-0.90029) {};
\end{scope}
\node[font=\small] at (0,-3.15) {(a)};
\begin{scope}[xshift=7.2cm]
\begin{scope}[scale=2.3]
\fill[okGreen!6] (0,0) circle (1);
\draw[okGreen,line width=.75pt] (0,0) circle (1);
\draw[black!45,thin,-{Stealth[length=1.6mm]}] (-1.22,0) -- (1.25,0) node[right,font=\scriptsize,inner sep=1pt] {$y$};
\draw[black!70,thin,-{Stealth[length=1.6mm]}] (0,-1.22) -- (0,1.3) node[above,font=\scriptsize,inner sep=1pt] {$z$};
\draw[okVerm,densely dashed,line width=.7pt] (0.85701,0.51531) -- (-0.83339,-0.55268);
\draw[okVerm,densely dashed,line width=.7pt] (-0.85701,0.51531) -- (0.83339,-0.55268);
\draw[black!75,thin] (0,0.30) arc[start angle=90,end angle=31.018,radius=0.30];
\node[font=\scriptsize] at (0.2068,0.3656) {$a^*$};
\draw[black!75,thin] (0,0.20) arc[start angle=90,end angle=213.551,radius=0.20];
\node[font=\scriptsize] at (-0.3443,-0.1053) {$d^*$};
\fill[black] (0,0) circle (0.022);
\node[font=\scriptsize,below,inner sep=5pt] at (0,0) {$O$};
\filldraw[fill=okBlue,draw=white,line width=.5pt] (0.00000,1.00000) circle (0.05);
\node[font=\scriptsize,text=okBlue!75!black,above left,inner sep=2.5pt] at (0.00000,1.00000) {$p_{0}$};
\filldraw[fill=okVerm,draw=white,line width=.5pt] (0.85701,0.51531) circle (0.05);
\node[font=\scriptsize,text=okVerm!75!black,above right,inner sep=2.5pt] at (0.85701,0.51531) {$p_{1}$};
\filldraw[fill=okVerm,draw=white,line width=.5pt] (-0.85701,0.51531) circle (0.05);
\node[font=\scriptsize,text=okVerm!75!black,above left,inner sep=2.5pt] at (-0.85701,0.51531) {$p_{2}$};
\filldraw[fill=okVerm,draw=white,line width=.5pt] (-0.83339,-0.55268) circle (0.05);
\node[font=\scriptsize,text=okVerm!75!black,below left,inner sep=2.5pt] at (-0.83339,-0.55268) {$p_{7}$};
\filldraw[fill=okVerm,draw=white,line width=.5pt] (0.83339,-0.55268) circle (0.05);
\node[font=\scriptsize,text=okVerm!75!black,below right,inner sep=2.5pt] at (0.83339,-0.55268) {$p_{8}$};
\end{scope}
\node[font=\small] at (0,-3.15) {(b)};
\end{scope}
\end{tikzpicture}

%% file: figs/charts.tex
\begin{tikzpicture}
\definecolor{okBlue}{HTML}{0072B2}%
\definecolor{okVerm}{HTML}{D55E00}%
\definecolor{okGreen}{HTML}{009E73}%
\definecolor{okPurple}{HTML}{CC79A7}%
\definecolor{okSky}{HTML}{56B4E9}%
\begin{scope}[xshift=0.0cm]
\begin{scope}[scale=2.3]
\draw[black!70,thin] (0.00000,-1.08128) -- (0.00000,1.08128);
\shade[ball color=okSky!22,opacity=.5] (0,0) circle (1);
\draw[black!55,thin] (0,0) circle (1);
\draw[okBlue,densely dotted,line width=.6pt] (-0.23648,0.55257) -- (-0.19113,0.56480) -- (-0.14423,0.57602) -- (-0.09604,0.58608) -- (-0.04688,0.59484) -- (0.00290,0.60219) -- (0.05292,0.60802) -- (0.10282,0.61229) -- (0.15219,0.61498) -- (0.20068,0.61609) -- (0.24795,0.61568) -- (0.29372,0.61383) -- (0.33773,0.61065) -- (0.33366,0.64655) -- (0.32871,0.68183) -- (0.32288,0.71619) -- (0.31616,0.74929) -- (0.30857,0.78084) -- (0.30015,0.81054) -- (0.29095,0.83815) -- (0.28106,0.86348) -- (0.27056,0.88638) -- (0.25956,0.90678) -- (0.24816,0.92464) -- (0.23648,0.94000) -- (0.19113,0.94755) -- (0.14423,0.95310) -- (0.09604,0.95647) -- (0.04688,0.95753) -- (-0.00290,0.95616) -- (-0.05292,0.95234) -- (-0.10282,0.94606) -- (-0.15219,0.93739) -- (-0.20068,0.92646) -- (-0.24795,0.91344) -- (-0.29372,0.89851) -- (-0.33773,0.88193) -- (-0.33366,0.86580) -- (-0.32871,0.84728) -- (-0.32288,0.82636) -- (-0.31616,0.80308) -- (-0.30857,0.77751) -- (-0.30015,0.74982) -- (-0.29095,0.72020) -- (-0.28106,0.68889) -- (-0.27056,0.65617) -- (-0.25956,0.62234) -- (-0.24816,0.58770) -- cycle;
\filldraw[okSky!45,draw=okBlue,line width=.6pt] (-0.12659,0.69526) -- (-0.10135,0.70046) -- (-0.07587,0.70523) -- (-0.05020,0.70954) -- (-0.02439,0.71339) -- (0.00150,0.71675) -- (0.02743,0.71962) -- (0.05335,0.72199) -- (0.07919,0.72386) -- (0.10490,0.72523) -- (0.13044,0.72610) -- (0.15575,0.72647) -- (0.18078,0.72635) -- (0.17693,0.74381) -- (0.17292,0.76090) -- (0.16878,0.77756) -- (0.16451,0.79375) -- (0.16011,0.80945) -- (0.15559,0.82460) -- (0.15097,0.83918) -- (0.14624,0.85317) -- (0.14143,0.86652) -- (0.13655,0.87923) -- (0.13159,0.89128) -- (0.12659,0.90265) -- (0.10135,0.90342) -- (0.07587,0.90360) -- (0.05020,0.90316) -- (0.02439,0.90210) -- (-0.00150,0.90042) -- (-0.02743,0.89811) -- (-0.05335,0.89517) -- (-0.07919,0.89163) -- (-0.10490,0.88747) -- (-0.13044,0.88273) -- (-0.15575,0.87742) -- (-0.18078,0.87156) -- (-0.17693,0.86007) -- (-0.17292,0.84793) -- (-0.16878,0.83515) -- (-0.16451,0.82174) -- (-0.16011,0.80772) -- (-0.15559,0.79313) -- (-0.15097,0.77798) -- (-0.14624,0.76232) -- (-0.14143,0.74618) -- (-0.13655,0.72960) -- (-0.13159,0.71261) -- cycle;
\draw[okBlue,densely dotted,line width=.6pt] (-0.65639,-0.16971) -- (-0.67043,-0.16136) -- (-0.68427,-0.15291) -- (-0.69788,-0.14438) -- (-0.71125,-0.13577) -- (-0.72436,-0.12709) -- (-0.73720,-0.11836) -- (-0.74974,-0.10958) -- (-0.76198,-0.10076) -- (-0.77391,-0.09192) -- (-0.78550,-0.08306) -- (-0.79675,-0.07420) -- (-0.80765,-0.06535) -- (-0.81194,-0.08266) -- (-0.81593,-0.10001) -- (-0.81962,-0.11738) -- (-0.82300,-0.13474) -- (-0.82605,-0.15208) -- (-0.82879,-0.16937) -- (-0.83119,-0.18659) -- (-0.83327,-0.20373) -- (-0.83502,-0.22076) -- (-0.83644,-0.23766) -- (-0.83752,-0.25442) -- (-0.83828,-0.27101) -- (-0.82745,-0.28031) -- (-0.81625,-0.28953) -- (-0.80470,-0.29867) -- (-0.79281,-0.30772) -- (-0.78059,-0.31666) -- (-0.76805,-0.32548) -- (-0.75521,-0.33417) -- (-0.74208,-0.34273) -- (-0.72867,-0.35113) -- (-0.71502,-0.35938) -- (-0.70113,-0.36747) -- (-0.68703,-0.37538) -- (-0.68594,-0.35901) -- (-0.68459,-0.34243) -- (-0.68296,-0.32568) -- (-0.68106,-0.30875) -- (-0.67890,-0.29168) -- (-0.67646,-0.27447) -- (-0.67376,-0.25716) -- (-0.67079,-0.23976) -- (-0.66756,-0.22230) -- (-0.66408,-0.20479) -- (-0.66036,-0.18725) -- cycle;
\filldraw[okSky!45,draw=okBlue,line width=.6pt] (-0.70935,-0.19712) -- (-0.71611,-0.19283) -- (-0.72281,-0.18851) -- (-0.72944,-0.18418) -- (-0.73600,-0.17982) -- (-0.74249,-0.17545) -- (-0.74891,-0.17105) -- (-0.75525,-0.16664) -- (-0.76152,-0.16222) -- (-0.76771,-0.15777) -- (-0.77381,-0.15332) -- (-0.77984,-0.14885) -- (-0.78579,-0.14438) -- (-0.78751,-0.15312) -- (-0.78915,-0.16186) -- (-0.79072,-0.17059) -- (-0.79221,-0.17931) -- (-0.79362,-0.18801) -- (-0.79495,-0.19669) -- (-0.79620,-0.20536) -- (-0.79737,-0.21400) -- (-0.79847,-0.22262) -- (-0.79948,-0.23121) -- (-0.80041,-0.23978) -- (-0.80127,-0.24831) -- (-0.79533,-0.25284) -- (-0.78931,-0.25735) -- (-0.78321,-0.26184) -- (-0.77702,-0.26631) -- (-0.77076,-0.27075) -- (-0.76442,-0.27517) -- (-0.75800,-0.27956) -- (-0.75150,-0.28392) -- (-0.74494,-0.28825) -- (-0.73830,-0.29255) -- (-0.73160,-0.29681) -- (-0.72483,-0.30105) -- (-0.72394,-0.29255) -- (-0.72297,-0.28401) -- (-0.72193,-0.27543) -- (-0.72082,-0.26683) -- (-0.71963,-0.25819) -- (-0.71838,-0.24953) -- (-0.71705,-0.24084) -- (-0.71565,-0.23213) -- (-0.71418,-0.22340) -- (-0.71264,-0.21465) -- (-0.71103,-0.20589) -- cycle;
\draw[okBlue,densely dotted,line width=.6pt] (0.85605,-0.01675) -- (0.86455,-0.00612) -- (0.87276,0.00456) -- (0.88066,0.01527) -- (0.88822,0.02599) -- (0.89545,0.03673) -- (0.90233,0.04746) -- (0.90886,0.05817) -- (0.91502,0.06884) -- (0.92082,0.07948) -- (0.92624,0.09006) -- (0.93128,0.10057) -- (0.93595,0.11100) -- (0.94109,0.09463) -- (0.94588,0.07817) -- (0.95032,0.06163) -- (0.95440,0.04502) -- (0.95811,0.02837) -- (0.96145,0.01169) -- (0.96440,-0.00499) -- (0.96698,-0.02166) -- (0.96917,-0.03829) -- (0.97098,-0.05486) -- (0.97240,-0.07137) -- (0.97344,-0.08778) -- (0.96886,-0.09863) -- (0.96388,-0.10950) -- (0.95851,-0.12035) -- (0.95276,-0.13118) -- (0.94661,-0.14197) -- (0.94010,-0.15272) -- (0.93321,-0.16341) -- (0.92595,-0.17403) -- (0.91835,-0.18456) -- (0.91041,-0.19499) -- (0.90213,-0.20532) -- (0.89354,-0.21552) -- (0.89233,-0.19939) -- (0.89076,-0.18311) -- (0.88885,-0.16671) -- (0.88658,-0.15020) -- (0.88395,-0.13361) -- (0.88098,-0.11696) -- (0.87766,-0.10026) -- (0.87400,-0.08353) -- (0.87000,-0.06679) -- (0.86567,-0.05007) -- (0.86101,-0.03339) -- cycle;
\filldraw[okSky!45,draw=okBlue,line width=.6pt] (0.89484,-0.03487) -- (0.89869,-0.02951) -- (0.90246,-0.02414) -- (0.90615,-0.01876) -- (0.90974,-0.01338) -- (0.91325,-0.00799) -- (0.91667,-0.00260) -- (0.91999,0.00279) -- (0.92322,0.00817) -- (0.92636,0.01356) -- (0.92941,0.01894) -- (0.93236,0.02431) -- (0.93522,0.02968) -- (0.93731,0.02132) -- (0.93931,0.01295) -- (0.94122,0.00457) -- (0.94303,-0.00381) -- (0.94475,-0.01219) -- (0.94638,-0.02058) -- (0.94792,-0.02897) -- (0.94936,-0.03734) -- (0.95070,-0.04572) -- (0.95195,-0.05408) -- (0.95311,-0.06243) -- (0.95416,-0.07077) -- (0.95132,-0.07619) -- (0.94838,-0.08161) -- (0.94534,-0.08702) -- (0.94220,-0.09243) -- (0.93897,-0.09784) -- (0.93565,-0.10323) -- (0.93223,-0.10861) -- (0.92872,-0.11399) -- (0.92512,-0.11934) -- (0.92143,-0.12469) -- (0.91765,-0.13001) -- (0.91379,-0.13532) -- (0.91271,-0.12702) -- (0.91153,-0.11870) -- (0.91027,-0.11036) -- (0.90892,-0.10200) -- (0.90747,-0.09363) -- (0.90593,-0.08525) -- (0.90431,-0.07686) -- (0.90259,-0.06847) -- (0.90078,-0.06007) -- (0.89889,-0.05167) -- (0.89691,-0.04327) -- cycle;
\draw[black!70,thin,-{Stealth[length=1.6mm]}] (0.00000,0.81915) -- (0.00000,1.08128) node[above,font=\scriptsize,inner sep=1pt] {$z$};
\filldraw[fill=okBlue,draw=white,line width=.5pt] (0.00000,0.81915) circle (0.05);
\node[circle,minimum size=12.0mm,inner sep=0pt,label={[inner sep=0.6pt,font=\scriptsize,text=okBlue!75!black]0:$p_{0}$}] at (0.00000,0.81915) {};
\filldraw[fill=okVerm,draw=white,line width=.5pt] (0.14882,-0.06198) circle (0.05);
\node[circle,minimum size=3.2mm,inner sep=0pt,label={[inner sep=0.6pt,font=\scriptsize,text=okVerm!75!black]-23:$p_{1}$}] at (0.14882,-0.06198) {};
\filldraw[fill=okBlue,draw=white,line width=.5pt] (-0.75802,-0.22351) circle (0.05);
\node[circle,minimum size=6.5mm,inner sep=0pt,label={[inner sep=0.6pt,font=\scriptsize,text=okBlue!75!black]-164:$p_{4}$}] at (-0.75802,-0.22351) {};
\filldraw[fill=okBlue,draw=white,line width=.5pt] (0.92782,-0.05301) circle (0.05);
\node[circle,minimum size=6.5mm,inner sep=0pt,label={[inner sep=0.6pt,font=\scriptsize,text=okBlue!75!black]-3:$p_{6}$}] at (0.92782,-0.05301) {};
\filldraw[fill=okVerm,draw=white,line width=.5pt] (0.14472,-0.92348) circle (0.05);
\node[circle,minimum size=3.2mm,inner sep=0pt,label={[inner sep=0.6pt,font=\scriptsize,text=okVerm!75!black]-81:$p_{8}$}] at (0.14472,-0.92348) {};
\end{scope}
\node[font=\small] at (0,-3.0) {(a)};
\end{scope}
\begin{scope}[xshift=7.2cm]
\begin{scope}[scale=2.3]
\draw[black!70,thin] (0.00000,-1.08128) -- (0.00000,1.08128);
\shade[ball color=okSky!22,opacity=.5] (0,0) circle (1);
\draw[black!55,thin] (0,0) circle (1);
\draw[okBlue,densely dotted,line width=.6pt] (-0.65639,0.63271) -- (-0.67043,0.62535) -- (-0.68427,0.61772) -- (-0.69788,0.60983) -- (-0.71125,0.60167) -- (-0.72436,0.59327) -- (-0.73720,0.58463) -- (-0.74974,0.57576) -- (-0.76198,0.56667) -- (-0.77391,0.55737) -- (-0.78550,0.54787) -- (-0.79675,0.53819) -- (-0.80765,0.52834) -- (-0.81194,0.51474) -- (-0.81593,0.50088) -- (-0.81962,0.48679) -- (-0.82300,0.47247) -- (-0.82605,0.45795) -- (-0.82879,0.44323) -- (-0.83119,0.42833) -- (-0.83327,0.41328) -- (-0.83502,0.39810) -- (-0.83644,0.38279) -- (-0.83752,0.36738) -- (-0.83828,0.35189) -- (-0.82745,0.36136) -- (-0.81625,0.37073) -- (-0.80470,0.37998) -- (-0.79281,0.38911) -- (-0.78059,0.39809) -- (-0.76805,0.40693) -- (-0.75521,0.41561) -- (-0.74208,0.42411) -- (-0.72867,0.43244) -- (-0.71502,0.44058) -- (-0.70113,0.44852) -- (-0.68703,0.45626) -- (-0.68594,0.47197) -- (-0.68459,0.48756) -- (-0.68296,0.50302) -- (-0.68106,0.51831) -- (-0.67890,0.53342) -- (-0.67646,0.54833) -- (-0.67376,0.56303) -- (-0.67079,0.57749) -- (-0.66756,0.59171) -- (-0.66408,0.60566) -- (-0.66036,0.61933) -- cycle;
\filldraw[okSky!45,draw=okBlue,line width=.6pt] (-0.70935,0.56850) -- (-0.71611,0.56442) -- (-0.72281,0.56027) -- (-0.72944,0.55606) -- (-0.73600,0.55180) -- (-0.74249,0.54748) -- (-0.74891,0.54310) -- (-0.75525,0.53867) -- (-0.76152,0.53419) -- (-0.76771,0.52966) -- (-0.77381,0.52507) -- (-0.77984,0.52044) -- (-0.78579,0.51576) -- (-0.78751,0.50861) -- (-0.78915,0.50140) -- (-0.79072,0.49413) -- (-0.79221,0.48681) -- (-0.79362,0.47944) -- (-0.79495,0.47202) -- (-0.79620,0.46456) -- (-0.79737,0.45704) -- (-0.79847,0.44949) -- (-0.79948,0.44190) -- (-0.80041,0.43426) -- (-0.80127,0.42660) -- (-0.79533,0.43123) -- (-0.78931,0.43582) -- (-0.78321,0.44037) -- (-0.77702,0.44488) -- (-0.77076,0.44935) -- (-0.76442,0.45378) -- (-0.75800,0.45816) -- (-0.75150,0.46249) -- (-0.74494,0.46678) -- (-0.73830,0.47101) -- (-0.73160,0.47520) -- (-0.72483,0.47934) -- (-0.72394,0.48703) -- (-0.72297,0.49469) -- (-0.72193,0.50230) -- (-0.72082,0.50987) -- (-0.71963,0.51739) -- (-0.71838,0.52486) -- (-0.71705,0.53228) -- (-0.71565,0.53964) -- (-0.71418,0.54694) -- (-0.71264,0.55419) -- (-0.71103,0.56138) -- cycle;
\draw[okBlue,densely dotted,line width=.6pt] (0.85605,0.47974) -- (0.86455,0.47011) -- (0.87276,0.46025) -- (0.88066,0.45018) -- (0.88822,0.43991) -- (0.89545,0.42945) -- (0.90233,0.41881) -- (0.90886,0.40801) -- (0.91502,0.39706) -- (0.92082,0.38597) -- (0.92624,0.37475) -- (0.93128,0.36342) -- (0.93595,0.35200) -- (0.94109,0.33744) -- (0.94588,0.32270) -- (0.95032,0.30778) -- (0.95440,0.29271) -- (0.95811,0.27750) -- (0.96145,0.26217) -- (0.96440,0.24673) -- (0.96698,0.23121) -- (0.96917,0.21563) -- (0.97098,0.19999) -- (0.97240,0.18433) -- (0.97344,0.16866) -- (0.96886,0.17969) -- (0.96388,0.19069) -- (0.95851,0.20165) -- (0.95276,0.21256) -- (0.94661,0.22341) -- (0.94010,0.23417) -- (0.93321,0.24485) -- (0.92595,0.25541) -- (0.91835,0.26586) -- (0.91041,0.27619) -- (0.90213,0.28637) -- (0.89354,0.29640) -- (0.89233,0.31235) -- (0.89076,0.32824) -- (0.88885,0.34405) -- (0.88658,0.35976) -- (0.88395,0.37536) -- (0.88098,0.39082) -- (0.87766,0.40612) -- (0.87400,0.42126) -- (0.87000,0.43620) -- (0.86567,0.45094) -- (0.86101,0.46546) -- cycle;
\filldraw[okSky!45,draw=okBlue,line width=.6pt] (0.89484,0.40626) -- (0.89869,0.40110) -- (0.90246,0.39589) -- (0.90615,0.39064) -- (0.90974,0.38535) -- (0.91325,0.38002) -- (0.91667,0.37465) -- (0.91999,0.36925) -- (0.92322,0.36380) -- (0.92636,0.35832) -- (0.92941,0.35281) -- (0.93236,0.34727) -- (0.93522,0.34171) -- (0.93731,0.33417) -- (0.93931,0.32659) -- (0.94122,0.31897) -- (0.94303,0.31132) -- (0.94475,0.30363) -- (0.94638,0.29591) -- (0.94792,0.28816) -- (0.94936,0.28039) -- (0.95070,0.27258) -- (0.95195,0.26476) -- (0.95311,0.25692) -- (0.95416,0.24906) -- (0.95132,0.25457) -- (0.94838,0.26007) -- (0.94534,0.26555) -- (0.94220,0.27101) -- (0.93897,0.27643) -- (0.93565,0.28184) -- (0.93223,0.28721) -- (0.92872,0.29256) -- (0.92512,0.29787) -- (0.92143,0.30315) -- (0.91765,0.30840) -- (0.91379,0.31361) -- (0.91271,0.32151) -- (0.91153,0.32938) -- (0.91027,0.33723) -- (0.90892,0.34504) -- (0.90747,0.35283) -- (0.90593,0.36058) -- (0.90431,0.36830) -- (0.90259,0.37597) -- (0.90078,0.38361) -- (0.89889,0.39121) -- (0.89691,0.39876) -- cycle;
\draw[okBlue,densely dotted,line width=.6pt] (-0.68921,-0.59272) -- (-0.67501,-0.60516) -- (-0.66048,-0.61742) -- (-0.64566,-0.62947) -- (-0.63055,-0.64130) -- (-0.61516,-0.65290) -- (-0.59952,-0.66426) -- (-0.58364,-0.67535) -- (-0.56755,-0.68616) -- (-0.55126,-0.69669) -- (-0.53479,-0.70692) -- (-0.51817,-0.71685) -- (-0.50141,-0.72646) -- (-0.49905,-0.71685) -- (-0.49649,-0.70694) -- (-0.49373,-0.69671) -- (-0.49077,-0.68619) -- (-0.48762,-0.67538) -- (-0.48426,-0.66430) -- (-0.48072,-0.65295) -- (-0.47699,-0.64136) -- (-0.47308,-0.62953) -- (-0.46899,-0.61748) -- (-0.46474,-0.60524) -- (-0.46032,-0.59280) -- (-0.47699,-0.58291) -- (-0.49354,-0.57274) -- (-0.50995,-0.56233) -- (-0.52620,-0.55167) -- (-0.54227,-0.54077) -- (-0.55814,-0.52966) -- (-0.57379,-0.51833) -- (-0.58920,-0.50681) -- (-0.60435,-0.49511) -- (-0.61924,-0.48324) -- (-0.63383,-0.47122) -- (-0.64812,-0.45907) -- (-0.65295,-0.47121) -- (-0.65753,-0.48323) -- (-0.66188,-0.49509) -- (-0.66598,-0.50678) -- (-0.66982,-0.51830) -- (-0.67340,-0.52962) -- (-0.67671,-0.54073) -- (-0.67976,-0.55161) -- (-0.68253,-0.56227) -- (-0.68503,-0.57268) -- (-0.68726,-0.58283) -- cycle;
\filldraw[okSky!45,draw=okBlue,line width=.6pt] (-0.63873,-0.59907) -- (-0.63117,-0.60503) -- (-0.62353,-0.61094) -- (-0.61583,-0.61679) -- (-0.60806,-0.62258) -- (-0.60023,-0.62832) -- (-0.59234,-0.63399) -- (-0.58439,-0.63960) -- (-0.57638,-0.64515) -- (-0.56831,-0.65062) -- (-0.56020,-0.65603) -- (-0.55204,-0.66138) -- (-0.54383,-0.66665) -- (-0.54239,-0.66138) -- (-0.54090,-0.65604) -- (-0.53936,-0.65063) -- (-0.53776,-0.64516) -- (-0.53611,-0.63962) -- (-0.53440,-0.63401) -- (-0.53264,-0.62834) -- (-0.53083,-0.62261) -- (-0.52896,-0.61682) -- (-0.52705,-0.61097) -- (-0.52508,-0.60506) -- (-0.52306,-0.59911) -- (-0.53126,-0.59380) -- (-0.53942,-0.58843) -- (-0.54752,-0.58299) -- (-0.55558,-0.57750) -- (-0.56359,-0.57194) -- (-0.57154,-0.56633) -- (-0.57943,-0.56066) -- (-0.58727,-0.55493) -- (-0.59504,-0.54916) -- (-0.60275,-0.54333) -- (-0.61039,-0.53745) -- (-0.61797,-0.53153) -- (-0.62004,-0.53745) -- (-0.62204,-0.54332) -- (-0.62399,-0.54915) -- (-0.62588,-0.55492) -- (-0.62771,-0.56064) -- (-0.62947,-0.56631) -- (-0.63118,-0.57192) -- (-0.63281,-0.57747) -- (-0.63439,-0.58296) -- (-0.63590,-0.58839) -- (-0.63735,-0.59376) -- cycle;
\draw[okBlue,densely dotted,line width=.6pt] (0.64812,-0.72798) -- (0.63383,-0.73754) -- (0.61924,-0.74685) -- (0.60435,-0.75589) -- (0.58920,-0.76467) -- (0.57379,-0.77315) -- (0.55814,-0.78134) -- (0.54227,-0.78922) -- (0.52620,-0.79678) -- (0.50995,-0.80402) -- (0.49354,-0.81093) -- (0.47699,-0.81750) -- (0.46032,-0.82372) -- (0.46474,-0.81433) -- (0.46899,-0.80458) -- (0.47308,-0.79449) -- (0.47699,-0.78407) -- (0.48072,-0.77331) -- (0.48426,-0.76225) -- (0.48762,-0.75088) -- (0.49077,-0.73923) -- (0.49373,-0.72731) -- (0.49649,-0.71513) -- (0.49905,-0.70271) -- (0.50141,-0.69007) -- (0.51817,-0.68355) -- (0.53479,-0.67675) -- (0.55126,-0.66966) -- (0.56755,-0.66229) -- (0.58364,-0.65464) -- (0.59952,-0.64674) -- (0.61516,-0.63858) -- (0.63055,-0.63017) -- (0.64566,-0.62153) -- (0.66048,-0.61267) -- (0.67501,-0.60359) -- (0.68921,-0.59432) -- (0.68726,-0.60676) -- (0.68503,-0.61901) -- (0.68253,-0.63106) -- (0.67976,-0.64289) -- (0.67671,-0.65448) -- (0.67340,-0.66583) -- (0.66982,-0.67691) -- (0.66598,-0.68772) -- (0.66188,-0.69824) -- (0.65753,-0.70846) -- (0.65295,-0.71838) -- cycle;
\filldraw[okSky!45,draw=okBlue,line width=.6pt] (0.61797,-0.72616) -- (0.61039,-0.73060) -- (0.60275,-0.73496) -- (0.59504,-0.73925) -- (0.58727,-0.74347) -- (0.57943,-0.74762) -- (0.57154,-0.75170) -- (0.56359,-0.75570) -- (0.55558,-0.75963) -- (0.54752,-0.76348) -- (0.53942,-0.76725) -- (0.53126,-0.77094) -- (0.52306,-0.77455) -- (0.52508,-0.76934) -- (0.52705,-0.76405) -- (0.52896,-0.75868) -- (0.53083,-0.75323) -- (0.53264,-0.74771) -- (0.53440,-0.74210) -- (0.53611,-0.73643) -- (0.53776,-0.73068) -- (0.53936,-0.72486) -- (0.54090,-0.71898) -- (0.54239,-0.71302) -- (0.54383,-0.70701) -- (0.55204,-0.70336) -- (0.56020,-0.69964) -- (0.56831,-0.69584) -- (0.57638,-0.69198) -- (0.58439,-0.68804) -- (0.59234,-0.68404) -- (0.60023,-0.67997) -- (0.60806,-0.67583) -- (0.61583,-0.67162) -- (0.62353,-0.66735) -- (0.63117,-0.66302) -- (0.63873,-0.65862) -- (0.63735,-0.66461) -- (0.63590,-0.67055) -- (0.63439,-0.67642) -- (0.63281,-0.68222) -- (0.63118,-0.68796) -- (0.62947,-0.69363) -- (0.62771,-0.69924) -- (0.62588,-0.70477) -- (0.62399,-0.71023) -- (0.62204,-0.71562) -- (0.62004,-0.72093) -- cycle;
\draw[black!70,thin,-{Stealth[length=1.6mm]}] (0.00000,0.81915) -- (0.00000,1.08128) node[above,font=\scriptsize,inner sep=1pt] {$z$};
\filldraw[fill=okVerm,draw=white,line width=.5pt] (0.14882,0.90621) circle (0.05);
\node[circle,minimum size=3.2mm,inner sep=0pt,label={[inner sep=0.6pt,font=\scriptsize,text=okVerm!75!black]81:$p_{2}$}] at (0.14882,0.90621) {};
\filldraw[fill=okBlue,draw=white,line width=.5pt] (-0.75802,0.49934) circle (0.05);
\node[circle,minimum size=6.5mm,inner sep=0pt,label={[inner sep=0.6pt,font=\scriptsize,text=okBlue!75!black]147:$p_{3}$}] at (-0.75802,0.49934) {};
\filldraw[fill=okBlue,draw=white,line width=.5pt] (0.92782,0.32884) circle (0.05);
\node[circle,minimum size=6.5mm,inner sep=0pt,label={[inner sep=0.6pt,font=\scriptsize,text=okBlue!75!black]20:$p_{5}$}] at (0.92782,0.32884) {};
\filldraw[fill=okVerm,draw=white,line width=.5pt] (0.14472,0.01802) circle (0.05);
\node[circle,minimum size=3.2mm,inner sep=0pt,label={[inner sep=0.6pt,font=\scriptsize,text=okVerm!75!black]7:$p_{7}$}] at (0.14472,0.01802) {};
\filldraw[fill=okBlue,draw=white,line width=.5pt] (-0.58298,-0.60124) circle (0.05);
\node[circle,minimum size=6.5mm,inner sep=0pt,label={[inner sep=0.6pt,font=\scriptsize,text=okBlue!75!black]-134:$p_{9}$}] at (-0.58298,-0.60124) {};
\filldraw[fill=okBlue,draw=white,line width=.5pt] (0.58298,-0.71916) circle (0.05);
\node[circle,minimum size=6.5mm,inner sep=0pt,label={[inner sep=0.6pt,font=\scriptsize,text=okBlue!75!black]-51:$p_{10}$}] at (0.58298,-0.71916) {};
\end{scope}
\node[font=\small] at (0,-3.0) {(b)};
\end{scope}
\end{tikzpicture}